\documentclass[12pt]{amsart}
\usepackage[utf8]{inputenc}
\usepackage[english]{babel}
\usepackage{cite}
\usepackage{amsthm,amsmath,amssymb,hyperref,amsfonts,adjustbox}
\usepackage{xurl}
\usepackage{mathrsfs}
\numberwithin{equation}{section}
\usepackage[shortlabels]{enumitem}
\usepackage{imakeidx}
\usepackage[normalem]{ulem}

\usepackage{bm} 

\usepackage{graphicx}
\usepackage[all]{xy}

\usepackage{tikz}
\usetikzlibrary{cd}
\usetikzlibrary{calc} 
\usetikzlibrary{decorations.pathmorphing} 

\tikzset{curve/.style={settings={#1},to path={(\tikztostart)
    .. controls ($(\tikztostart)!\pv{pos}!(\tikztotarget)!\pv{height}!270:(\tikztotarget)$)
    and ($(\tikztostart)!1-\pv{pos}!(\tikztotarget)!\pv{height}!270:(\tikztotarget)$)
    .. (\tikztotarget)\tikztonodes}},
    settings/.code={\tikzset{quiver/.cd,#1}
        \def\pv##1{\pgfkeysvalueof{/tikz/quiver/##1}}},
    quiver/.cd,pos/.initial=0.35,height/.initial=0}

\tikzset{tail reversed/.code={\pgfsetarrowsstart{tikzcd to}}}
\tikzset{2tail/.code={\pgfsetarrowsstart{Implies[reversed]}}}
\tikzset{2tail reversed/.code={\pgfsetarrowsstart{Implies}}}
\tikzset{no body/.style={/tikz/dash pattern=on 0 off 1mm}}

\usepackage{xcolor}

\usepackage{float}

\newcommand{\mTA}[2]{\mathcal{T}^{#1}_{#2}(A)}
\newcommand{\mCA}[2]{\mathcal{C}^{#1}_{#2}(A)}

\newcommand{\nCA}[1]{\overline C_{#1}(A)}

\theoremstyle{plain}
\newtheorem{theorem}{Theorem}[section]
\newtheorem{proposition}[theorem]{Proposition}
\newtheorem{corollary}[theorem]{Corollary}
\newtheorem{lemma}[theorem]{Lemma}

\theoremstyle{definition}
\newtheorem{definition}[theorem]{Definition}

\theoremstyle{remark}
\newtheorem{remark}[theorem]{Remark}
\newtheorem{example}[theorem]{Example}

\numberwithin{equation}{section}

\newcommand{\K}{\ensuremath{\Bbbk}}

\renewcommand{\S}{\mathbb S}

\newcommand{\oA}{\overline A}
\newcommand{\oC}{\overline C}

\newcommand{\rad}{\operatorname{rad}}
\newcommand{\Hom}{\operatorname{Hom}}
\newcommand{\Ker}{\operatorname{Ker}}
\newcommand{\Coker}{\operatorname{Coker}}

\newcommand{\Ext}{\operatorname{Ext}}
\newcommand{\Ann}{\operatorname{Ann}}
\renewcommand{\Im}{\operatorname{Im}}

\newcommand{\id}{\operatorname{id}}

\newcommand{\Tot}{\operatorname{Tot}}
\newcommand{\Char}{\operatorname{char}}

\newcommand{\Mod}{\operatorname{-Mod}}

\newcommand{\HH}{\ensuremath{\mathsf{HH}}}

\begin{document}

\title{Hochschild cohomology for infinitesimal deformations}
\author[E. Jerez]{Emmanuel Jerez}
\address{Guangdong Technion Israel Institute of Technology (GTIIT), Shantou, Guangdong Province, China}
\email{ars.ejerez@icloud.com}

\author[M. J. Redondo]{Mar\'\i a Julia Redondo}
\address{Instituto de Matem\'atica (INMABB), Departamento de Matem\'atica, Universidad Nacional del Sur (UNS)-CONICET, Bah\'\i a Blanca, Argentina \newline
\hspace*{\parindent}
Guangdong Technion Israel Institute of Technology (GTIIT), Shantou, Guangdong Province, China}
\email{mredondo@uns.edu.ar}

\author[L. Rom\'an]{Lucrecia Rom\'an}
\address{Instituto de Matem\'atica (INMABB), Departamento de Matem\'atica, Universidad Nacional del Sur (UNS)-CONICET, Bah\'\i a Blanca, Argentina}
\email{lroman@uns.edu.ar}



\thanks{The second author is a research member of CONICET (Argentina).}

\begin{abstract}
Let $A$ be an algebra over a field $\K$, let $f$ be a Hochschild $2$-cocycle of $A$,
and let $A_f$ be the corresponding infinitesimal deformation of $A$ over the ring of
dual numbers $R=\K[t]/(t^2)$. 
We show that the Hochschild cohomology of $A_f$,
both as an $R$-algebra and as a $\K$-algebra, can be computed from the Hochschild
complex of $A$ by means of explicit operations built from $f$: the cup product, the
Gerstenhaber bracket and the iterated Gerstenhaber composition products of $f$
with itself. 
 Over $R$, we obtain a long exact sequence whose
connecting morphisms are given by the Gerstenhaber bracket $[f,-]$, and we describe
the algebra structure of $\HH^*_R(A_f)$. Over $\K$, we use the perturbation lemma to
construct, for any $A$-bimodule $M$, a small complex computing $\HH^*_\K(A_f,M)$, whose
differential we describe in closed form, and we compute the connecting morphism, which yields a similar complex computing $\HH^*_\K(A_f)$. When the composition product $f\circ f$ vanishes, these cohomologies are described in terms of
$\HH^*_\K(A)$, the cup product $f\cup-$ and the bracket $[f,-]$. We illustrate the
results with several examples, including gentle algebras and truncated polynomial
algebras.
\end{abstract}

\maketitle
\section*{Introduction}

Given an associative $\K$-algebra $A$, its Hochschild cohomology $\HH_\K^*(A)$ is a graded $\K$-vector space that has two operations: the cup product and the Gerstenhaber bracket. These structures endow $\HH_\K^*(A)$ with a Gerstenhaber algebra structure which is a derived invariant, see \cite{K04}. In general, computing this cohomology and describing its Gerstenhaber algebra structure requires a large number of computations.

Gerstenhaber's deformation theory \cite{G64} explains the central role of $\HH^*_\K(A)$ in the study of deformations: $\HH^2_\K(A)$ parametrizes
the infinitesimal deformations of $A$, and the obstructions to extending them lie in
$\HH^3_\K(A)$. In this paper we address the converse question: how does the Hochschild
cohomology change under an infinitesimal deformation?

Let $R=\K[t]/(t^2)$ be the ring of dual numbers. Every Hochschild $2$-cocycle $f$ of $A$ defines an associative $R$-algebra $A_f=A[t]/(t^2)$ with product $(a_0+a_1t)\cdot_f(b_0+b_1t)=a_0b_0+(a_0b_1+a_1b_0+f(a_0\otimes b_0))t$, and every infinitesimal deformation of $A$ is of this form, up to equivalence. The algebra $A_f$ can be regarded either as an $R$-algebra or as a $\K$-algebra, and both Hochschild cohomologies are of interest. Although $A_f$ is a very small modification of $A$, its Hochschild cohomology as a $\K$-algebra is in general not easy to compute: $A_f$ is not a trivial extension of $A$ unless $f$ is a coboundary, and, in general, no convenient projective resolution of $A_f$ is available. Our main result is that both cohomologies can be computed from the Hochschild complex of $A$ by means of explicit operations built from $f$, namely the cup product, the Gerstenhaber bracket and the iterated Gerstenhaber composition products $f^{\langle s\rangle}=f\circ\cdots\circ f$; when $f\circ f=0$, they are essentially described in terms of $\HH^*_\K(A)$ and the maps induced by $f\cup-$ and $[f,-]$. No assumption on $A$ is needed, apart from $\K$ being a field.

\emph{The cohomology over $R$.} The Hochschild complex of $A_f$ over $R$ is a deformation of $C^*_\K(A)\otimes_\K R$, and we obtain (Theorems \ref{HH sobre R} and \ref{t: algebra HHR}):

\medskip
\noindent\textbf{Theorem A.} There is a long exact sequence
\[
\cdots\to\HH^n_\K(A)\to\HH^n_R(A_f)\to\HH^n_\K(A)\xrightarrow{\Delta^{n+1}}\HH^{n+1}_\K(A)\to\cdots
\]
with $\Delta^{n}=(-1)^{n}[[f],-]$. Moreover, there is an isomorphism of algebras
\[
\HH^*_R(A_f)\cong\bigoplus_{n\geq0}\Ker\Delta^{n+1}\oplus\Coker\Delta^n,
\]
where the right-hand side has an explicit product.

\medskip
In particular, $\HH^*_R(A_f)$ is an infinitesimal deformation of $\HH^*_\K(A)$ if $[f,-]$ vanishes on $\HH^*_\K(A)$, and, if $\HH^*_\K(A)$ is finite-dimensional in each degree, only in this case (Corollaries \ref{c: HHR deformation} and \ref{c: graded deformation}). In Section \ref{s: spectral} we relate both cohomologies by a Grothendieck spectral sequence (Theorem \ref{t: spectral}), which, however, does not degenerate in general (Remark \ref{r: 3.4}).

\emph{The cohomology over $\K$.} This is the main part of the paper. We first reduce the computation of $\HH^*_\K(A_f,M)$, for an $A$-bimodule $M$, to a complex of $A$-bimodules, which is the total complex of a double complex whose rows are, up to shift, projective resolutions of $A$ of the form $\Tot(\overline C_*(A)^{\otimes_A(r+1)})$. Contracting each row onto the normalized Hochschild resolution and treating the vertical differential as a perturbation, the perturbation lemma \cite{C} yields a small complex. The main difficulty is to compute the perturbed differential, which is an infinite sum of iterated compositions; we show that it can be computed in closed form (Proposition \ref{p: explicit computation of Gamma s} and Theorem \ref{HH sobre k con M general}):

\medskip
\noindent\textbf{Theorem B.} For any $A$-bimodule $M$, $\HH^*_\K(A_f,M)$ is the cohomology of the complex
\[
\mathcal K^n(M)=\bigoplus_{r=0}^{n}\overline C^{\,n-r}_\K(A,M),\qquad \delta=\dot d+\sum_{s\geq0}\dot\Gamma^{(s)},
\]
where $\dot d$ is the Hochschild differential on each row, and $\dot\Gamma^{(s)}$ maps the row $r+s+1$ to the row $r$ by $g\mapsto c\,f^{\langle s+1\rangle}\cup g$,
for an explicit coefficient $c$, which is, up to sign, a Gaussian binomial coefficient evaluated at $q=-1$.

\medskip
When $f\circ f=0$, all the cochains $f^{\langle s\rangle}$ with $s\geq2$ vanish, and $\mathcal K(M)$ splits as a direct sum of mapping cones of $f\cup-$. We obtain (Theorem \ref{HH sobre k con M}):

\medskip
\noindent\textbf{Theorem C.} If $f\circ f=0$, then, for any $A$-bimodule $M$,
\[
\HH^n_\K(A_f,M)\cong\bigoplus_{k=0}^{\lfloor n/2\rfloor}\Coker\Gamma_M^{n-2k}\oplus\Ker\Gamma_M^{n-2k+1},
\]
where $\Gamma^m_M=f\cup-\colon\HH^{m-2}_\K(A,M)\to\HH^m_\K(A,M)$.

\medskip

Finally, the short exact sequence $0\to At\to A_f\to A\to0$ reduces the computation of $\HH^*_\K(A_f)$ to that of the connecting morphism, since both $At\cong A$ and $A$ are $A$-bimodules, and their cohomologies are given by Theorem B. We compute this connecting morphism explicitly on the small complex $\mathcal K(A)$, and we obtain (Proposition \ref{p: connecting morphism formulas} and Theorem \ref{t: CIA}):

\medskip
\noindent\textbf{Theorem D.} The Hochschild cochain complex of $A_f$ is quasi-isomorphic to the complex $\mathcal K(A)\oplus\mathcal K(A)$ with differential
\[
\begin{pmatrix}\delta&0\\ \mathfrak e&\delta\end{pmatrix},
\]
where $\delta$ is the differential of Theorem B, and $\mathfrak e$ is given by $g\mapsto-[g,f]$ on each row, by $g\mapsto\pm2g$ from the odd rows to the next row, and by $g\mapsto c\,f(f^{\langle j\rangle}\otimes g)$ from the row $r$ to the row $r-j$. In particular,
\begin{multline*}
\HH^n_\K(A_f)\cong\Coker\bigl(\mathfrak e\colon H^{n-1}(\mathcal K(A))\to H^n(\mathcal K(A))\bigr)\\\oplus\Ker\bigl(\mathfrak e\colon H^{n}(\mathcal K(A))\to H^{n+1}(\mathcal K(A))\bigr).
\end{multline*}

\medskip
When $f\circ f=0$, and under an additional condition on a certain map $\theta$, Theorem D expresses $\HH^*_\K(A_f)$ in terms of $\HH^*_\K(A)$, the cup product $f\cup-$ and the bracket $[f,-]$ (Corollary \ref{c: HH sobre k f circ f}). Thus, in this case, once the Gerstenhaber structure of $\HH^*_\K(A)$ is known, $\HH^*_\K(A_f)$ is obtained by linear algebra.

\emph{Examples.} In Section \ref{s: examples} we apply these results to oriented cycles with a monomial relation, to gentle algebras, and to truncated polynomial algebras $\K[x]/(x^m)$, where $A_f\cong\K[x]/(x^{2m})$ and our computation agrees with the known one \cite{H00}. For gentle algebras we show that, in characteristic different from $2$ and under some conditions on $f$, $\HH^n_\K(A_f)$ coincides in degrees $n\geq3$ with the Hochschild cohomology of the trivial deformation $A\otimes_\K R$, and we give examples showing that these conditions cannot be dropped. The examples also show that the characteristic of $\K$ plays a role: the maps $\pm2$ of Theorem D vanish in characteristic $2$.

For finite-dimensional algebras $A=\K Q/I$, the small complexes can be replaced by their
relative versions over the subalgebra $E$ spanned by the trivial paths, which are finite-dimensional in each degree; we have
implemented the resulting complex of Theorem~D in Python, see Remark \ref{e: bounded quiver algebras}.

When $f$ is a coboundary, $A_f\cong A\otimes_\K R$ is a split algebra in the sense of \cite{CMRS}, and our results recover those of \cite{CMRS} for $M=A$; for instance, the maps $\pm2$ of Theorem~D give the connecting morphism of \cite[Theorem~4.1]{CMRS}. When $f$ is not a coboundary, the extension $0\to At\to A_f\to A\to0$ does not split, and the new terms involving $f$ are the reason why we use the perturbation lemma. Presentations of $A_f$ by quiver and relations and its behavior under Morita equivalence were studied in \cite{RRRV22}.

The paper is organized as follows. Section \ref{s: preliminaries}  contains the preliminaries about Hochschild cohomology and deformations of algebras. 
In Section \ref{s: HHR} we study the Hochschild cohomology $\HH^*_R(A_f)$ of the deformed algebra $A_f$ considered as an algebra over $R$. In Section \ref{s: spectral} we present a spectral sequence relating $\HH^*_R(A_f)$ and $\HH^*_\K(A_f)$.
In Section \ref{s: small complex} we construct, by means of the perturbation lemma, the small complex $\mathcal K(M)$ that allows us to compute $\HH^*_\K(A_f,M)$ for any $A$-bimodule $M$. In Section \ref{s: e} we compute the connecting morphism of the long exact sequence induced by $0 \to J \to A_f \to A \to 0$, where $J:= At$, on this small complex, and we obtain $\HH^*_\K(A_f)$. Section \ref{s: examples} contains the examples.

\section{Preliminaries}\label{s: preliminaries}

Throughout this work, all rings and algebras are assumed to be unital, and all ring or algebra morphisms are assumed to preserve the unit element, unless explicitly stated otherwise; furthermore, if $\S$ is a commutative ring and the context is clear, the unadorned tensor product $\otimes$ will denote the tensor product over $\S$ (i.e., $\otimes = \otimes_\S$).
We also adopt the convention that empty tensor factors are omitted from displayed
tensors; in particular, an element of $A^{\otimes 0}$ occurring as a tensor factor
is not written.
We fix a field $\K$, and we denote by $R=\K[t]/(t^{2})$ the ring of dual numbers.

For a
complex $(X,d)$ and $r\in\mathbb{Z}$, the shifted complex $X[r]$ is given by
\[
X[r]_n:=X_{n+r},\qquad d^{X[r]}:=(-1)^r d,
\]
and for a map $\varphi\colon X\to Y$ we set $\varphi[r]_n:=\varphi_{n+r}$.
For complexes $X$ and $Y$ of $A$-bimodules there are canonical isomorphisms
\[
\Tot(X\otimes_A Y)[r]\cong\Tot\bigl(X[r]\otimes_A Y\bigr)
\cong\Tot\bigl(X\otimes_A Y[r]\bigr),
\]
where the first one is the identity and the second one is given by $x\otimes y\mapsto(-1)^{r|x|}x\otimes y$.
We only use even shifts. In that case all the signs above are trivial,
so a shift only changes the indexing; accordingly, we use the same symbol
for a map and its even shifts.

\subsection{Hochschild cohomology}\label{subsect:cohom}

Given a commutative ring $\S$ and a unital associative $\S$-algebra $A$,
the Hochschild resolution of $A$ is given by 
\begin{equation}\label{resolucion}
C_*(A) = (A \otimes_\S A^{\otimes n} \otimes_\S A,d_{n})_{n \geq 0},
\end{equation}
where $A^{\otimes n}$ denotes the $n$-fold tensor product of $A$ with itself over $\S$. The map 
 $d_n : A \otimes A^{\otimes n} \otimes A \to A \otimes A^{\otimes n-1} \otimes A$ is defined by $ d_n = \sum_{i=0}^n (-1)^i d_n^i$ with
\[ d_n^i(a_0 \otimes \cdots \otimes a_{n+1}) = a_0 \otimes \cdots \otimes a_i a_{i+1} \otimes \cdots \otimes a_{n+1}\]
for any $n\geq 1$, $d_0: A \otimes_\S A \to 0$, and the augmentation map $\varepsilon:  A \otimes_\S A \to A$ is defined by $\varepsilon(a \otimes b)= ab$. For an elementary tensor $a_0 \otimes a_1 \otimes  \cdots \otimes  a_n \otimes a_{n+1}$, we call $a_1, \dots , a_n$ its \emph{entries}, and $a_0, a_{n+1}$ its left and right \emph{outer
coefficients}, respectively.

For any $A$-bimodule $M$, if we apply the functor $\Hom_{A^e}(-, M)$ to the Hochschild resolution $C_*(A)$, using the isomorphism
\[\Hom_{A^e}(A\otimes V \otimes A, M) \cong \Hom_\S(V, M), \quad
\tilde g \mapsto g\]
given by $g(v) = \tilde g(1 \otimes v\otimes 1)$, we get the Hochschild complex of $A$ with coefficients in $M$
\begin{equation}\label{HH} C_\S^*(A,M) = (\Hom_\S(A^{\otimes n}, M),{\dot d}^{n+1})_{n \geq 0} \end{equation}
with the map ${\dot d}^1:M\to\Hom_\S (A, M)$ defined by $\dot d^1(m)(a)= am-ma$, for $a\in A, m \in M$, and $\dot d^{n}= \sum_{j=0}^{n}(-1)^{j} \dot d^{n}_j$ given by
\begin{align*}\notag
	{\dot d}_0^{n}(h)(a_1\otimes\cdots\otimes a_n) & = a_1h(a_2\otimes\cdots\otimes a_n), \\ 
	{\dot d}_j^{n}(h)(a_1\otimes\cdots\otimes a_n)  & = h(a_1\otimes\cdots\otimes a_{j}a_{j+1}\otimes\cdots\otimes a_n), \quad 1 \leq j \leq n-1,\\ 
	{\dot d}_{n}^{n}(h)(a_1\otimes\cdots\otimes a_n) & =h(a_1\otimes\cdots\otimes a_{n-1})a_n,
\end{align*}
for an $\S$-linear map $h : A^{\otimes n-1}\to M$ and $a_1,\ldots,a_n\in A$. Here and in what follows, we write $\dot\varphi$ for the map induced by $\varphi$ after applying a functor $\Hom_{A^e}(-,M)$; for instance, $\dot d$ denotes the dual of $d$.

The $n$-th Hochschild cohomology group of the $\S$-algebra $A$ with coefficients in $M$ is the $n$-th cohomology group of this complex, and it is denoted by $\HH_\S^n(A,M)$.

If $M=A$, it is a classical result that the cochain complex $C_\S^*(A)= C_\S^*(A,A)$ is a differential graded associative algebra with the cup product, and $C_\S^{*+1}(A)$ is a differential graded Lie algebra with the Gerstenhaber bracket \cite{G63}, see \cite[Chap. 1]{W19}. These operations are defined as follows: for any $g \in C_\S^n(A), h \in C_\S^m(A)$, \[g\cup h \in C_\S^{n+m}(A), \quad [g,h] \in C_\S^{n+m-1}(A),\]
\[ (g \cup h) (a_1 \otimes \cdots \otimes a_{n+m}) = g( a_1 \otimes \cdots \otimes a_n) h(a_{n+1} \otimes \cdots \otimes  a_{n+m})\]
and  
\begin{align}
    g \circ h &=	\sum_{i=0}^{n-1} (-1)^{i(m+1)} g(\id^{\otimes i} \otimes h \otimes \id^{\otimes n-i-1}),  \label{semicorchete} \\  
    [g,h] & = g \circ h - (-1)^{(n-1)(m-1)} 	h \circ g. \label{corchete}
\end{align}
Moreover, the Hochschild cohomology $\HH_\S^*(A,M)$ of an $\S$-algebra $A$ with coefficients in an $A$-bimodule $M$ is a module over the Hochschild cohomology ring $\HH_\S^*(A)$. This module structure is inherited from the ring structure of $\HH_\S^*(A)$ via the cup product, where the operation is defined as follows:
for any $g \in C_\S^n(A)$ and $ h \in C_\S^m(A,M)$, \[g\cup h \in C_\S^{n+m}(A,M),\]
\[ (g \cup h) (a_1 \otimes \cdots \otimes a_{n+m}) = g( a_1 \otimes \cdots \otimes a_n) h(a_{n+1} \otimes \cdots \otimes  a_{n+m}).\]
If we identify $\S$ with
the $\S$-submodule $\S \cdot 1_A$ of the $\S$-algebra $A$, and consider the quotient
$\S$-module $\overline A = A/\S$,  the kernels of the projections 
\[ A \otimes_\S A^{\otimes n} \otimes_\S A \to  A \otimes_\S \overline{A}^{\otimes n}\otimes_\S A  \]
form an exact complex $B_*(A)$.   The quotient $\nCA{*} = C_*(A)/B_*(A)$ is a resolution of the $A^e$-module $A$ which is quasi-isomorphic to $C_*(A)$, and it is the so-called normalized Hochschild resolution.
If $A$ and $\overline{A}$ are projective as $\S$-modules, the Hochschild cohomology $\HH_\S^*(A, M)$ is naturally isomorphic to the derived functor $\Ext_{A^e}^*(A, M)$; in this case, the normalized Hochschild resolution $\nCA{*}$ is a projective resolution of $A$ as an $A^e$-module and can be used to compute the Hochschild cohomology $\HH_\S^*(A, M)$ of $A$ with coefficients in the $A$-bimodule $M$.
When we apply the functor $\Hom_{A^e}(-, M)$ to the normalized Hochschild resolution $\nCA{*}$, we get the so-called normalized Hochschild complex
\begin{equation}\label{normalizada}
\overline C_\S^*(A,M) := (\Hom_\S(\overline{A}^{\otimes n}, M),{\dot d}^{n+1})_{n \geq 0}.
\end{equation}
In order to reduce symbolic overload, and when the context is clear, we identify the class \(\overline{a} \in \overline{A}\) with \(a\) itself. In particular, \(1_A = 0\) in $\overline{A}$.

We refer the reader to \cite{L92, W94, W19}, for instance, for unexplained notions.

\subsection{Deformations of associative algebras}\label{subsect:DeforAlg}
Throughout the paper we identify $V\otimes_\K R$ with $V\oplus Vt$ for any vector space $V$,
via $v\otimes 1\mapsto v$ and $v\otimes t\mapsto vt$. 
An infinitesimal deformation of an associative $\K$-algebra $A$ is an associative $R$-algebra structure on $A[t]/(t^{2})$ such that, modulo the ideal generated by $t$, the multiplication corresponds to that on $A$. More precisely:
\begin{definition}\label{def:inf def}
	Let $f \in \Hom_\K(A \otimes_\K A, A)$.
	Let $A_f := A \otimes_{\K} R =  A[t]/(t^{2})$ be the $R$-module with multiplication given by
	\begin{align}\label{formula deformacion}
		(a_0+a_1t)\cdot_f(b_0+b_1t) = a_0 b_0 + (a_0 b_1 + a_1 b_0 + f(a_0 \otimes b_0))t.
	\end{align}
	If this product is associative, we say that $A_f$ is an infinitesimal deformation of $A$.
\end{definition}

It is a classical result that the product described in \eqref{formula deformacion} defines a deformation if and only if $f$ is a Hochschild $2$-cocycle. 
For a Hochschild $2$-cocycle $f$ and $s\geq1$, we define recursively the Hochschild cochains $f^{\langle s\rangle}\in C^{\,s+1}_\K(A)$ by
\begin{equation}\label{eq: f s}
f^{\langle1\rangle}:=f,\qquad f^{\langle s+1\rangle}:=f^{\langle s\rangle}\circ f,
\end{equation}
that is, by \eqref{semicorchete},
\[
f^{\langle s+1\rangle}(a_1\otimes\cdots\otimes a_{s+2})
=\sum_{j=1}^{s+1}(-1)^{j-1}
f^{\langle s\rangle}\bigl(a_1\otimes\cdots\otimes a_{j-1}\otimes f(a_j\otimes a_{j+1})\otimes a_{j+2}\otimes\cdots\otimes a_{s+2}\bigr).
\]
In particular $f^{\langle2\rangle}=f\circ f$, so $f\circ f=0$ if and only if $f^{\langle s\rangle}=0$ for all $s\geq2$.

\section{Hochschild cohomology of the \texorpdfstring{$R$}{R}-algebra \texorpdfstring{$A_f$}{Af}}\label{s: HHR}

In this section, we study the Hochschild cohomology $\HH^*_R(A_f)$ of the $R$-algebra $A_f$ and establish its connection with the Hochschild cohomology $\HH^*_\K(A)$ of the $\K$-algebra $A$ through a long exact sequence whose connecting morphisms are defined by the Gerstenhaber bracket $[f,-]$.

Let $C_R^*(A_f)= (\Hom_R(A_f^{\otimes_R n}, A_f), {\dot d}_f^{n+1})$ and $C_\K^*(A)=( \Hom_\K(A^{\otimes_\K n}, A), {\dot d}^{n+1})$ be the Hochschild complexes for the $R$-algebra $A_f$ and for the $\K$-algebra $A$, respectively.
Recall that, as usual, we identify $V\otimes_\K R$ with $V\oplus Vt$ for any vector space $V$.
The isomorphism of $R$-modules $A_f^{\otimes_R n} \cong A^{\otimes_\K  n} \otimes_\K R$ given by
\[ (a_1 + b_1 t) \otimes_R \cdots  \otimes_R (a_n + b_n t) \mapsto  a_1 \otimes \cdots \otimes a_n + \sum_{i=1}^n (a_1 \otimes \cdots \otimes a_{i-1} \otimes b_i \otimes a_{i+1} \otimes \cdots \otimes a_n) t\]
shows that any $R$-linear map $g: A_f^{\otimes_Rn} \to A_f$
is determined by its values on the elements $a_1 \otimes \cdots \otimes a_n$. Hence we have an isomorphism
\[ \Xi^n:  \Hom_R (A_f^{\otimes_R n}, A_f) \to  \Hom_\K(A^{\otimes_\K n}, A) \otimes_\K R\]
 given by 
$\Xi^n (g) = g_1  + g_2  t$,
where $g(a_1 \otimes \cdots \otimes a_n) =g_1(a_1 \otimes \cdots \otimes a_n) + g_2(a_1 \otimes \cdots \otimes a_n) t$; explicitly,
\begin{equation}\label{iso}
\begin{aligned}
g &((a_1  + b_1 t) \otimes \cdots  \otimes (a_n + b_n t))  = g_1 (a_1 \otimes \cdots \otimes a_n) \\
 & + \left( g_2 (a_1 \otimes \cdots \otimes a_n) +  \sum_{i=1}^n g_1 (a_1 \otimes \cdots \otimes a_{i-1} \otimes b_i \otimes a_{i+1} \otimes \cdots \otimes a_n)\right) t. 
\end{aligned} 
\end{equation}

\begin{lemma} \label{lemma 2.1} The maps $\Xi^*$ induce an isomorphism of 
cochain complexes
\[ C_R^*(A_f) = (C_R^n(A_f), {\dot d}_f^{n+1}) \cong (C_\K^n(A) \otimes_\K R, \delta^{n+1})\]
where $\delta^{n+1}(g_1 + g_2 t) = {\dot d}^{n+1} (g_1) + ({\dot d}^{n+1} (g_2) + (-1)^{n+1} [f,g_1])t$. 
\end{lemma}

\begin{proof}
Let $g\in C^n_R(A_f)$ with $\Xi^n(g)=g_1 +g_2 t$. Since ${\dot d}_f^{n+1}(g)$ is $R$-linear,
it is determined by its values at $a_1\otimes\cdots\otimes a_{n+1}$ with $a_i\in A$.
By \eqref{formula deformacion} and \eqref{iso},
\begin{align*}
a_1\cdot_f & g(a_2\otimes\cdots\otimes a_{n+1})
= a_1g_1(a_2\otimes\cdots \otimes a_{n+1}) \\
&\quad+ \bigl(a_1g_2(a_2\otimes\cdots \otimes a_{n+1})+f(a_1\otimes g_1(a_2\otimes\cdots \otimes a_{n+1}))\bigr)t,\\
g(a_1 & \otimes \cdots\otimes a_j\cdot_f a_{j+1}\otimes\cdots \otimes a_{n+1})
= g_1(a_1 \otimes \cdots\otimes a_ja_{j+1}\otimes\cdots \otimes a_{n+1}) \\
&\quad+\bigl(g_2(a_1 \otimes \cdots\otimes a_ja_{j+1}\otimes\cdots \otimes a_{n+1})\\
&\qquad+g_1( a_1 \otimes\cdots\otimes f(a_j\otimes a_{j+1})\otimes\cdots \otimes a_{n+1})\bigr)t, \qquad  1 \leq j \leq n,\\
g(a_1 & \otimes\cdots\otimes a_n)\cdot_f a_{n+1}
= g_1(a_1 \otimes \cdots \otimes a_{n})a_{n+1} \\
&\quad+ \bigl(g_2(a_1 \otimes \cdots \otimes a_n)a_{n+1}+f(g_1(a_1 \otimes \cdots \otimes a_n)\otimes a_{n+1})\bigr)t.
\end{align*}
Taking the alternating sum we get $\Xi^{n+1}({\dot d}_f^{n+1}g)={\dot d}^{n+1}g_1+({\dot d}^{n+1}g_2+E)t$, where
\[
E= f(\id\otimes g_1)+\sum_{j=1}^{n}(-1)^j g_1(\id^{\otimes j-1}\otimes f\otimes\id^{\otimes n-j})+(-1)^{n+1}f(g_1\otimes\id).
\]
On the other hand, by \eqref{semicorchete} and \eqref{corchete}, 
\[ [f,g_1]=f(g_1\otimes\id)+(-1)^{n+1}f(\id\otimes g_1)
        +(-1)^{n+1}\sum_{j=1}^{n}(-1)^{j}g_1(\id^{\otimes j-1}\otimes f\otimes\id^{\otimes n-j}),\]
so $E=(-1)^{n+1}[f,g_1]$.
\end{proof}

Observe that any Hochschild $2$-cocycle $f: A \otimes A  \to A$ induces a Hochschild $2$-cocycle $\hat f: C_\K^*(A) \otimes_\K C_\K^*(A) \to C_\K^*(A)$ of the graded algebra $(C_\K^*(A), \cup)$
given by $\hat f(g_1 \otimes g_2)= f (g_1 \otimes g_2)$,
where, for $g_1 \in C_\K^n(A)$ and $g_2 \in C_\K^m(A)$, $f(g_1 \otimes g_2) \in C_\K^{n+m}(A)$ is the cochain $\mathbf{a} \otimes \mathbf{b} \mapsto f (g_1(\mathbf{a}) \otimes g_2(\mathbf{b}))$, with $\mathbf{a} \in  A^{\otimes n}$ and $\mathbf{b} \in A^{\otimes m}$.
Indeed, evaluating at $\mathbf{a} \otimes \mathbf{b} \otimes \mathbf{c}$ and using that $f$ is a $2$-cocycle, we get
\[
g_1 \cup f (g_2 \otimes g_3) - f (g_1 \cup g_2 \otimes g_3)+ f (g_1 \otimes g_2 \cup g_3) - f (g_1 \otimes g_2) \cup g_3 =0. \]

 \begin{theorem}\label{t: CR deformation} The graded associative algebra $C_R^*(A_f)$ is an infinitesimal deformation of the graded associative algebra $C_\K^*(A)$ with respect to the Hochschild $2$-cocycle $\hat f$. 
 \end{theorem}
 
 \begin{proof} Let $g\in C^n_R(A_f)$, $h\in C^m_R(A_f)$ with $\Xi^n(g)=g_1+g_2t$ and $\Xi^m(h)=h_1+h_2t$, and let $\cup_f$ denote the cup product of $C^*_R(A_f)$. For $\mathbf a\in A^{\otimes n}$ and $\mathbf b\in A^{\otimes m}$ we have
\[
(g\cup_f h)(\mathbf a\otimes\mathbf b)=g(\mathbf a)\cdot_f h(\mathbf b)
= (g_1 \cup h_1)(\mathbf a\otimes\mathbf b) + \bigl(g_1 \cup h_2 + g_2 \cup h_1 + f( g_1 \otimes h_1)\bigr)(\mathbf a\otimes\mathbf b) \, t.
\]
Hence $\Xi$ is an isomorphism of graded algebras between $(C_R^*(A_f),\cup_f)$ and $C_\K^*(A)\otimes_\K R$ endowed with the product deformed by $\hat f$.
 \end{proof}

\begin{theorem}\label{HH sobre R}
There exists a long exact sequence
\begin{multline*}
    0 \to \HH_\K^0(A) \to \HH_R^0(A_f) \to \HH_\K^0(A) \to \HH_\K^1(A)  \to  \\
    \cdots \to \HH_\K^n(A) \to \HH_R^n(A_f) \to \HH_\K^n(A) \to \HH_\K^{n+1}(A) \to   \cdots
\end{multline*}
with connecting morphisms 
$\Delta^n=(-1)^{n}[[f], -]  : \HH_\K^{n-1}(A) \to \HH_\K^{n}(A)$.
\end{theorem}

\begin{proof} 
By Lemma \ref{lemma 2.1}, the maps $\iota(h)=0 + ht$ and $\pi(g_1 + g_2 t) = g_1$ give a short exact sequence of cochain complexes
\[ 0 \to (C_\K^*(A),{\dot d}) \xrightarrow{\ \iota \ } (C_\K^*(A)\otimes_\K R,\delta) \xrightarrow{\ \pi \ } (C_\K^*(A),{\dot d})\to 0. \]
If $h \in C_\K^n(A)$ is a cocycle, then $h+0t$ is a lift of $h$ and $\delta^{n+1}(h+0t)= (-1)^{n+1}[f,h]t = \iota((-1)^{n+1}[f,h])$. 
Hence $\Delta^{n+1} ([h])=(-1)^{n+1}[[f],[h]]$. 
\end{proof}
For each $n$, the long exact sequence of Theorem \ref{HH sobre R} gives a short exact sequence
\[ 0 \to \Coker{\Delta^{n}} \xrightarrow{\ \iota_*\ } \HH_R^n(A_f) \xrightarrow{\ \pi_*\ } \Ker{\Delta^{n+1}} \to 0,\]
where $\iota_*$ and $\pi_*$ are induced by $\iota$ and $\pi$.
Fix a linear section $\sigma$ of $\pi_*$. For every cocycle $g_0$ whose class lies in $\Ker\Delta^{n+1}$
there is a cochain $g_0'\in C^n_\K(A)$ such that $\sigma([g_0])=[g_0+g_0't]$: if
$\sigma([g_0])=[h_0+h_1t]$, then $h_0=g_0+{\dot d}u$ for some $u\in C^{n-1}_\K(A)$, and since
$\delta(u)={\dot d}u+(-1)^n[f,u]t$ we may take $g_0'=h_1-(-1)^n[f,u]$. We fix such a choice for
every cocycle $g_0$. Then
\begin{equation}\label{eq: splitting HHR}
\Ker{\Delta^{n+1}}\oplus \Coker{\Delta^{n}}\longrightarrow \HH_R^n(A_f),
\qquad
([g_0],[g_1])\longmapsto [g_0 +( g_1 + g'_0 )t]
\end{equation}
is an isomorphism of vector spaces, with inverse $[g_0+g_1t]\mapsto([g_0],[g_1-g_0'])$; note
that $[g_0 + (g_1 + g'_0)t] = \sigma([g_0])+\iota_*([g_1])$, so it does not depend on the choice of representatives, and $g_1-g_0'$ is a cocycle, since $\iota(g_1-g_0')=(g_0+g_1t)-(g_0+g_0't)$ is a
$\delta$-cocycle and $\iota$ is an injective morphism of complexes.

Let $\star$ be the product in $\bigoplus_{n\geq 0}\Ker{\Delta^{n+1}}\oplus \Coker{\Delta^{n}}$ defined as follows:
\[(g_0, g_1)\star (h_0, h_1) = (g_0 \cup h_0 ,  g_0 \cup h_1 + g_1 \cup h_0 + \tilde f (g_0 \otimes h_0))
		\]
where $\tilde{f}(g\otimes h)= f(g\otimes h) + g' \cup h + g\cup h' - (g\cup h)'$, and $g_0, g_1, h_0, h_1$ are cocycles representing the corresponding classes.

\begin{theorem}\label{t: algebra HHR}
The map  \eqref{eq: splitting HHR}  is an isomorphism of $\K$-algebras \[(\HH^*_R(A_f) , \cup_f) \cong(\bigoplus_{n\geq 0}\Ker{\Delta^{n+1}}\oplus \Coker{\Delta^{n}}, \star)\]
where $\Delta^n$ is the connecting morphism of Theorem \ref{HH sobre R}.
\end{theorem}

\begin{proof}
Let $(g_0,g_1)$ and $(h_0,h_1)$ be homogeneous elements. By Theorem \ref{t: CR deformation},
\begin{multline*}
[g_0+(g_1+g_0')t]\cup_f[h_0+(h_1+h_0')t]\\
=\bigl[g_0\cup h_0+\bigl(g_0\cup h_1+g_1\cup h_0+g_0\cup h_0'+g_0'\cup h_0+f(g_0\otimes h_0)\bigr)t\bigr].
\end{multline*}
Applying the inverse of \eqref{eq: splitting HHR} to the right-hand side, that is, subtracting $(g_0\cup h_0)'$ from the coefficient of $t$, we get $(g_0,g_1)\star(h_0,h_1)$. In particular, $\star$ is well defined and associative.
\end{proof}

\begin{corollary}\label{c: HHR deformation}
	If $\Delta^n=0$ for all $n$, then $\HH^*_R(A_f)$ is an infinitesimal deformation of $\HH^*_\K(A)$ with respect to the Hochschild $2$-cocycle $\tilde f$.
\end{corollary}

\begin{proof}
In this case $\Ker\Delta^{n+1}=\Coker\Delta^n=\HH^n_\K(A)$, so, by Theorem \ref{t: algebra HHR}, $\HH^*_R(A_f)\cong\HH^*_\K(A)\otimes_\K R$ with the product $(g_0+g_1t)(h_0+h_1t)=g_0\cup h_0+(g_0\cup h_1+g_1\cup h_0+\tilde f(g_0\otimes h_0))t$, and the action of $t$ corresponds to $g_0\mapsto g_0t$. Since this product is associative, $\tilde f$ is a Hochschild $2$-cocycle of $\HH^*_\K(A)$.
\end{proof}

\begin{corollary}\label{c: HHR dimension}
If $\dim \HH^n_\K (A)$ is finite for some $n$, then \[\dim \HH^n_R(A_f)= 2 \dim \HH^n_\K(A)\]  if and only if \[[[f], \HH^{n-1}_\K(A)]=0=[[f], \HH^n_\K(A)].\]
\end{corollary}

\begin{proof}
By \eqref{eq: splitting HHR}, $\dim\HH^n_R(A_f)=2\dim\HH^n_\K(A)-\operatorname{rk}\Delta^n-\operatorname{rk}\Delta^{n+1}$.
\end{proof}

\begin{corollary}\label{c: graded deformation}
       If $\HH^n_{\K}(A)$ is finite-dimensional for every $n$, then 
       $\HH^*_{R}(A_f)$ is a graded infinitesimal deformation of $\HH^*_{\K}(A)$ if and only if $\Delta^n = 0$ for all  $n$.
\end{corollary}

\begin{proof}
If $\Delta^n=0$ for all $n$, we apply Corollary \ref{c: HHR deformation}. Conversely, if $\HH^*_R(A_f)$ is a graded infinitesimal deformation of $\HH^*_\K(A)$, then $\HH^n_R(A_f)\cong\HH^n_\K(A)\otimes_\K R$ as vector spaces for all $n$, and $\Delta^n=0$ for all $n$ by Corollary \ref{c: HHR dimension}.
\end{proof}

Finally, we present a result concerning $\HH_R^*(A_f,M)$ that will be used in the next section  for $M=A_f/At$ and $M=At$.

\begin{theorem} \label{bimodulo anulado por t}
    If $M$ is an $A_f$-bimodule such that $Mt=0=tM$, then $M$ is an $A$-bimodule and $\HH^*_R(A_f, M) \cong \HH^*_\K(A,M)$.
\end{theorem}

\begin{proof} The actions of $A_f$ on $M$ factor through $A_f/(t)\cong A$, so $M$ is an $A$-bimodule.
An $R$-linear map $g\colon A_f^{\otimes_R n}\to M$ satisfies $g(xt)=g(x)t=0$, hence it factors through $A_f^{\otimes_R n}\otimes_R R/(t)\cong A^{\otimes_\K n}$.
Therefore $g\mapsto g_1:=g|_{A^{\otimes n}}$ is an isomorphism $\Hom_R (A_f^{\otimes_R n}, M) \to  \Hom_\K(A^{\otimes_\K n}, M)$, that is,
\[
g ((a_1  + b_1 t) \otimes \cdots  \otimes (a_n + b_n t))  = g_1 (a_1 \otimes \cdots \otimes a_n).\]
It commutes with the differentials because $a\cdot_f b\equiv ab$ modulo $t$ and the actions of $A_f$ on $M$ factor through $A$.
\end{proof}

 \section{A spectral sequence relating \texorpdfstring{$\HH^*_R(A_f)$}{HH\_R(Af)} and \texorpdfstring{$\HH^*_\K(A_f)$}{HH\_k(Af)}}\label{s: spectral}

In this section we present a spectral sequence relating the Hochschild cohomologies $\HH^*_R(A_f)$ and $\HH^*_\K(A_f)$.
Since we will consider $A_f$ as an algebra over $\K$ and over $R$, we denote by
$A_f^e:= A_f \otimes_\K A_f^{\rm op}$ and $A_{f}^{e_{R}}:= A_{f} \otimes_{R} A_{f}^{\rm op}$
the respective enveloping algebras. As usual, we identify $A_f^e$-modules with
$A_f$-bimodules (on which $\K$ acts centrally) via $(a\otimes b)\cdot v=avb$; in
particular, $t\otimes1$ and $1\otimes t$ act on an $A_f^e$-module $V$ by $v\mapsto tv$
and $v\mapsto vt$, respectively.

Since $t$ is central in $A_f$, the algebra $A_f^{e_R}$ is the quotient of $A_f^e$ by the ideal generated by $t\otimes 1-1\otimes t$; thus $A_f^{e_R}$-modules are the $A_f^e$-modules $V$ such that $tv=vt$ for all $v\in V$.
For an $A_f^e$-module $W$ we put
\[
W^R:=\{w \in W : tw = wt\}\cong\Hom_{R^{e}}(R, W),\qquad g\mapsto g(1).
\]

\begin{lemma}\label{l: invariants adjunction}
    Let $W$ be an $A_f^e$-module. Then $W^R$ is an $A_f^{e_R}$-module and, for every $A_f^{e_R}$-module $V$, the composition with the inclusion $W^R\subseteq W$ gives a natural isomorphism
    \[
    \Hom_{A_{f}^{e_{R}}}(V, W^R)\xrightarrow{\ \sim\ }\Hom_{A_{f}^{e}}(V, W).
    \]
    In particular, $\Hom_{A_{f}^{e}}(A_{f}, W)\cong\Hom_{A_{f}^{e_{R}}}(A_{f}, \Hom_{R^{e}}(R, W))$.
\end{lemma}

\begin{proof}
Since $t$ is central in $A_f$, $W^R$ is an $A_f^e$-submodule of $W$, and it is an $A_f^{e_R}$-module as observed above.
If $\varphi\colon V\to W$ is a morphism of $A_f^e$-modules, then $t\varphi(v)=\varphi(tv)=\varphi(vt)=\varphi(v)t$, so $\varphi$ takes values in $W^R$.
\end{proof}

 \begin{proposition}\label{p: injectives}
    Let \(Q\) be an injective \(A_{f}^{e}\)-module. Then
    \begin{enumerate}
        \item[(1)] \(Q\) is an injective \(R\)-bimodule;
        \item[(2)] \(Q^R=\Hom_{R^{e}}(R,Q)\) is an injective \(A_{f}^{e_{R}}\)-module.
    \end{enumerate}
\end{proposition}

\begin{proof}
Recall that a functor admitting an exact left adjoint preserves injective objects \cite[Proposition 2.3.10]{W94}.
\begin{enumerate}
    \item[(1)] The restriction functor $A_f^e\Mod\to R^e\Mod$ is right adjoint to $A_f^e\otimes_{R^e}-$, which is exact because $A_f^e\cong A^e\otimes_\K R^e$ is a free $R^e$-module.
    \item[(2)] By Lemma \ref{l: invariants adjunction}, the functor $(-)^R\colon A_f^e\Mod\to A_f^{e_R}\Mod$ is right adjoint to the (exact) restriction functor along $A_f^e\to A_f^{e_R}$. \qedhere
\end{enumerate}
\end{proof}

\begin{theorem}\label{t: spectral}
   For any  \(A_{f}^e\)-module $M$ there exists a spectral sequence 
   \[
    E_{2}^{p,q} = \HH_R^{p}(A_f,  \HH_\K^q(R, M))
    \implies
    \HH_{\K}^{p+q}(A_f, M).
\]
In particular, if \(M = A_{f}\) and \(\Char \K \neq 2\), then
\[
    E_2^{p,q} = \begin{cases}
        \HH_{R}^{p}(A_f), & \text{if } q = 0, \\
         \HH_\K^p(A), & \text{if } q \geq 1,
    \end{cases}
\]
and, if $\Char \K =2$, then $E_2^{p,q} =\HH_{R}^{p}(A_f)$ for any $p,q$.
\end{theorem}

\begin{proof} This is the Grothendieck spectral sequence of the composition of the functors
  \[G=(-)^R\colon A_f^e\Mod\to A_f^{e_R}\Mod\quad\text{and}\quad F=\Hom_{A_f^{e_R}}(A_f,-).\] 
  Indeed, $F\circ G=\Hom_{A_f^e}(A_f,-)$ by Lemma \ref{l: invariants adjunction}, and $G$ preserves injectives by Proposition \ref{p: injectives}(2). Since $A_f$ is projective over $\K$ and over $R$, the right derived functors of $FG$ and $F$ are $\HH^*_\K(A_f,-)$ and $\HH^*_R(A_f,-)$, respectively. Finally, by Proposition \ref{p: injectives}(1), an injective resolution of $M$ by $A_f^e$-modules is also an injective resolution by $R^e$-modules, so $R^qG(M)=\Ext^q_{R^e}(R,M)=\HH^q_\K(R,M)$, endowed with its natural structure of $A_f^{e_R}$-module.
  
  If we consider the resolution for $R$ as an $R$-bimodule given in \cite[Exercise 9.1.4]{W94}, a direct computation shows that, for any $R$-bimodule $M$,
   \[ \HH_\K^n(R,M) \cong 
\begin{cases}
    \Ker \mathbf{t}^-, & \mbox{if $n=0$,} \\
    \Ker \mathbf{t}^-/\Im \mathbf{t}^{+}, & \mbox{if $n$ is even and $n>0$,} \\
    \Ker \mathbf{t}^+/\Im \mathbf{t}^{-}, & \mbox{if $n$ is odd,}
\end{cases}\]
where the maps $\mathbf{t}^\pm: M \to M$ are given by 
\[
    \mathbf{t}^+(m) = tm + mt , \qquad
    \mathbf{t}^-(m) = tm - mt
\]
for any $m \in M$. In particular, if $M=A_f$  and $\Char \K \not =2$, then 
\[
   \Ker \mathbf{t}^+  = At, \quad   \Im \mathbf{t}^+  = At, \quad 
   \Ker \mathbf{t}^-  = A_f  \mbox{ and }  \Im \mathbf{t}^-  = 0
\]
and hence
\[ \HH_\K^n(R,A_f) \cong 
\begin{cases}
    A_f, & \mbox{if $n=0$,} \\
    A_f/At, & \mbox{if $n$ is even and $n>0$,} \\
    At, & \mbox{if $n$ is odd.}
\end{cases}\]
Both $A_f/At$ and $At$ are $A_f$-bimodules annihilated by $t$, isomorphic to $A$ with the action induced by $A_f\to A$. Using Theorem \ref{bimodulo anulado por t}, we get that $\HH^*_R(A_f, A_f/At) \cong \HH^*_R(A_f, At) \cong \HH^*_\K(A)$.
If $\Char \K =2$, then $\Ker \mathbf{t}^\pm  = A_f$ and   $\Im \mathbf{t}^\pm  = 0$,
and hence $\HH_\K^n(R,A_f) \cong 
 A_f$  for any $n\geq 0$.
\end{proof}

\begin{remark}\label{r: 3.4} The spectral sequence of Theorem \ref{t: spectral} relates the two Hochschild co-
homologies of $A_f$ in a conceptual way, but in general it does not degenerate at
$E_2$, so it does not determine $\HH^*_\K(A_f)$ by itself. For instance, let $A = \K[x]/(x^m)$,
with $m \geq 2$ and $\Char \K = 0$, and let $f$ be as in Example \ref{ex: truncated}. By that example, $\dim \HH^0_R(A_f ) = 2m$,  $\dim \HH^n_R(A_f ) = m - 1$ for $n > 0$, $\dim \HH^0_\K(A) = m$ and $\dim \HH^n_\K(A) = m - 1$ for $n > 0$. Hence the terms of total degree $2$ in $E_2$ have
dimension $(m - 1) + (m - 1) + m = 3m - 2$, while $\dim \HH^2_\K(A_f ) = 2m - 1$, since
$A_f \cong \K[x]/(x^{2m})$. For this reason, in Sections \ref{s: small complex} and \ref{s: e} we follow a different approach,
and compute $\HH^*_\K(A_f , M )$ and $\HH^*_\K(A_f )$ by means of a small complex.
\end{remark}

\section{A small complex computing \texorpdfstring{$\HH^*_\K(A_f,M)$}{HH(Af,M)}}\label{s: small complex}
Recall that $A_f \cong A \oplus J$ as $\K$-vector spaces, with $J = A t$.
Every \(2\)-cocycle \(f \in C_{\K}^{2}(A)\) is
cohomologous to a normalized one, and cohomologous cocycles
give isomorphic deformations. Hence, without loss of generality,
    we may assume that
    \[
        f(a\otimes1)=f(1\otimes a)=0
        \qquad \text{for all } a \in A;
    \]
   then all the cochains $f^{\langle s\rangle}$ of \eqref{eq: f s}  are normalized as well.
    Moreover,  we compute Hochschild cohomology using the normalized
    resolution, hence we may regard \(f\) as an element of
    \(
        \Hom_{\K}(\oA \otimes \oA,A).
    \)
Recall that for any morphism $\varphi$ we denote its image under the functor $\Hom_{A^e}(-, M)$ by $\dot{\varphi} := \Hom_{A^e}(\varphi, M)$.

In this section we construct a small complex computing $\HH^*_\K(A_f,M)$ for any $A$-bimodule $M$.
In Subsection \ref{subsect:adjoint} we show that $\HH^*_\K(A_f,M)$ can be computed by means of the complex of $A$-bimodules $\Phi(\oC_*(A_f))$, which is the total complex of a double complex $\Omega(A)$ (Subsection \ref{subsect:double complex}).
In Subsection \ref{subsect: complejo T} we identify the rows of $\Omega(A)$ with the complexes $\mTA{r}{*}\cong\Tot(\nCA{*}^{\otimes_A (r+1)})[-2r]$, and in Subsection \ref{SDR data} we contract each of them onto $\nCA{*}[-2r]$.
Finally, we describe the vertical differential (Subsection \ref{subsect: vertical}) and we treat it as a perturbation (Subsection \ref{subsect: perturbation lemma}); this gives the small complex of Subsection \ref{subsect: HH Af M}.

\subsection{Reduction to \texorpdfstring{$A$}{A}-bimodules} \label{subsect:adjoint}

Let $\pi\colon A_f\to A$, $a+bt\mapsto a$, be the canonical algebra epimorphism, and let $\pi^e\colon A_f^e\to A^e$ be the induced epimorphism, whose kernel is generated by $t\otimes 1$ and $1\otimes t$.
For any $A_f$-bimodule $W$, we define
\begin{equation}\label{eq: Phi}
    \Phi(W):= A^e\otimes_{A_f^e}W\cong W/(tW+Wt)
\end{equation}
(recall that $t$ is central in $A_f$).
Thus $\Phi(W)$ is an $A$-bimodule with actions $a \cdot \overline{w}= \overline{a w}$ and $\overline{w} \cdot a= \overline{w a}$, and $\Phi(g)(\overline{w}) = \overline{g(w)}$ for any morphism $g$ of $A_f$-bimodules.
We also consider the restriction of scalars along $\pi^{e}$,
\[
    \Psi: A^{e}\Mod \to A_{f}^{e}\Mod,
    \qquad
    (a + bt)\cdot m = am,
    \quad
    m \cdot (a + bt) = ma.
\]

\begin{proposition}\label{p: adjunction}
    Let $p_W\colon W\twoheadrightarrow\Phi(W)$ be the canonical projection.
    The functor $\Phi$ is left adjoint to $\Psi$, that is, there is a natural isomorphism
    \[
       \Hom_{A^{e}}(\Phi(W), M) \cong \Hom_{A_f^{e}}(W, \Psi(M)),
   \qquad \eta\mapsto \eta\circ p_W,
    \]
    for any \(W \in A_{f}^{e}\operatorname{-Mod}\) and \(M \in A^{e}\operatorname{-Mod}\).
    Moreover, $\Phi$ preserves projective objects and $\Phi(A_f^e)\cong A^e$.
    In particular, if \(M\) is an \(A\)-bimodule, viewed as an \(A_f\)-bimodule via \(\pi\),
    then the functors \(\Hom_{A_f^{e}}(-, M)\) and \(\Hom_{A^{e}}(\Phi(-), M)\) are naturally isomorphic.
\end{proposition}

\begin{proof}
The first statement is the usual adjunction between extension and restriction of scalars along $\pi^e$.
Since $\Psi$ is exact, its left adjoint $\Phi$ preserves projective objects. Finally, $\Phi(A_f^e)=A^e\otimes_{A_f^e}A_f^e\cong A^e$.
\end{proof}

\subsection{The double complex \texorpdfstring{$\Omega(A)$}{Omega(A)}} \label{subsect:double complex}

Let $\oC_*(A_f)= (A_f \otimes \oA_f^{\otimes n} \otimes A_f, d_n)_{n \geq 0}$ be the normalized Hochschild resolution of $A_f$. Since $\oA_f \cong \oA \oplus J$, we have
\begin{equation}\label{eq: oC Af decomposition}
\Phi(\oC_n(A_f))=A\otimes(\oA\oplus J)^{\otimes n}\otimes A=\bigoplus_{r\geq0} A\otimes B^r_n\otimes A,
\end{equation}
where $B^r_{n}$ is the direct summand of $(\oA \oplus J)^{\otimes n}$ formed by the tensors with exactly $r$ entries in $J$, that is,
\begin{equation}\label{eq: B r n}
    B^r_n := \bigoplus_{\substack{p_1 + \cdots + p_{r+1} = n - r \\ p_i \geq 0}} \oA^{\otimes p_1} \otimes J \otimes \oA^{\otimes p_2} \otimes J \otimes \cdots \otimes J \otimes \oA^{\otimes p_{r+1}}.
\end{equation}
We set
\begin{equation}\label{eq: Omega A}
    \Omega^r_n(A) := A \otimes B_{n-r}^r \otimes A,
\end{equation}
so that $\Phi(\oC_n(A_f))=\bigoplus_r\Omega^r_{n+r}(A)$, and \(\Omega^r_{n} (A) = 0\) whenever \(n < 2r\).
For $x,y\in A_f$ we have $x\cdot_f y=x\cdot_0 y+f\bigl(\pi(x)\otimes\pi(y)\bigr)t$, where $\cdot_0$ is the product \eqref{formula deformacion} with $f=0$, that is, the multiplication in the trivial extension $A\oplus J$.
Since $\Phi$ kills the tensors having an outer coefficient in $J$, the terms $f(\pi(x)\otimes\pi(y))t$  only survive in the faces that do not involve the outer coefficients, where they increase the number of entries in $J$ by one. Hence $\Phi(d)=\partial+\gamma$, where $\partial^r_n\colon\Omega^r_n(A)\to\Omega^r_{n-1}(A)$ is given by
\[
  \begin{aligned}
    &\partial_n^r(a\otimes x_1\otimes\cdots\otimes x_{n-r}\otimes b)\\
    &\quad= \pi(a\cdot_0 x_1)\otimes x_2\otimes\cdots
      \otimes x_{n-r}\otimes b\\
      &\qquad+ \sum_{i=1}^{n-r-1} (-1)^{i}
      a\otimes x_1\otimes\cdots\otimes x_{i-1}
      \otimes (x_i\cdot_0 x_{i+1})
      \otimes x_{i+2}\otimes\cdots\otimes x_{n-r}\otimes b\\
    &\qquad+ (-1)^{n-r} a\otimes x_1\otimes\cdots
      \otimes x_{n-r-1}\otimes \pi(x_{n-r}\cdot_0 b),
  \end{aligned}
\]
and $\gamma^r_n\colon\Omega^r_n(A)\to\Omega^{r+1}_n(A)$ is the morphism of $A$-bimodules given by
\begin{multline*}
  \gamma_n^r(1\otimes x_1\otimes\cdots\otimes x_{n-r}\otimes 1)\\
  = \sum_{\substack{1\le i\le n-r-1\\
                    x_i,x_{i+1}\in\oA}}
    (-1)^i\,
    1\otimes x_1\otimes\cdots\otimes x_{i-1}
    \otimes f(x_i\otimes x_{i+1})t
    \otimes x_{i+2}\otimes\cdots\otimes x_{n-r}\otimes 1.
\end{multline*}
Thus \(\Phi(\oC_*(A_f))\) is the total complex of the double complex
\[
  \Omega(A)
  := \bigl(\Omega_n^r(A),\partial_n^r,\gamma_n^r\bigr)_{n\ge 2r\ge 0},
\]
whose zeroth row \(\Omega_*^0(A)\) is the normalized Hochschild
resolution \(\nCA{*}\) of \(A\).

\subsection{The complexes \texorpdfstring{\(\mTA{r}{*}\)}{T(A)}} \label{subsect: complejo T}
Let $\mCA{r}{*}:= \nCA{*}[-2r]$.
Set $\mTA{0}{*}:=\nCA{*}$ and, for $r\geq 1$,
\[
\mTA{r}{*}:=\Tot\bigl(\mTA{r-1}{*}\otimes_A \mCA{1}{*} \bigr).
\]
Explicitly, $\mTA{r}{p}=0$ for $p<2r$ and
\[
\mTA{r}{*} \cong \Tot(\nCA{*}^{\otimes_A (r+1)})[-2r].
\]
\emph{Notation for tensors.} Let
\[
\mathbf y=\mathbf y_0\otimes_A\cdots\otimes_A\mathbf y_r\in\mTA{r}{*},\qquad
\mathbf y_i=b_i\otimes\mathbf a_i\otimes c_i\in\nCA{n_i},
\]
be an elementary tensor, with $b_i,c_i\in A$ and $\mathbf a_i=a_{i,1}\otimes\cdots\otimes a_{i,n_i}\in\oA^{\otimes n_i}$.
The $\mathbf a_i$ are the \emph{blocks} of $\mathbf y$, the blocks $\mathbf a_i$ with $i<r$ (that is, all of them except the last one) are its \emph{leading blocks}, the $b_i$ and $c_i$ (the outer coefficients of its factors $\mathbf y_i$) are its outer coefficients, and $n_0+\cdots+n_r$ is its \emph{length}.
We say that $\mathbf y$ is \emph{normalized} if all its outer coefficients are equal to $1$.
We write $r_{\mathbf y}:=r$ and $p_{\mathbf y}:=n_0+\cdots+n_r+2r$, so that $\mathbf y\in\mTA{r_{\mathbf y}}{p_{\mathbf y}}$.
For $1\leq u\leq v\leq n_i$ we write $\mathbf a_i^{[u:v]}:=a_{i,u}\otimes\cdots\otimes a_{i,v}$; if $u>v$, then $\mathbf a_i^{[u:v]}$ denotes the empty block.
Finally, we put $\mathfrak u:=1\otimes1\in\nCA{0}$; a factor $\mathfrak u$ of a tensor is a factor with empty block and outer coefficients equal to $1$. 

\begin{proposition}\label{p: r resolutions of A}
For any $r\geq 1$ there is an isomorphism of complexes
\[
\varphi^{r}\colon\Omega^{r}_*(A)\longrightarrow
\Tot\bigl(\Omega^{r-1}_*(A)\otimes_A\mathcal{C}^1_*(A)\bigr).
\]
Consequently, $\Omega^r_*(A)[2r]$ is a projective resolution of the
$A$-bimodule $A$ for every $r\geq0$.
\end{proposition}

\begin{proof}
Let $x=1\otimes x_1\otimes\cdots\otimes x_m\otimes 1\in\Omega^{r}_n(A)$, so that
$m=n-r$ and exactly $r$ of the entries $x_i$ lie in $J$. Let $x_p=at$ be the
last entry in $J$, and put $q:=m-p$, so that $x_i\in\overline{A}$ for $p<i\leq m$.
Define $\varphi^{r}$ as the morphism of $A$-bimodules induced by
\[
x\longmapsto(-1)^{r(q+1)}
\bigl(1\otimes x_1\otimes\cdots\otimes x_{p-1}\otimes 1\bigr)\otimes_A
\bigl(a\otimes x_{p+1}\otimes\cdots\otimes x_m\otimes 1\bigr).
\]
The left factor has exactly $r-1$ entries in $J$, so it lies in $\Omega^{r-1}_{p+r-2}(A)$.
The faces $d^i$ of $\partial$ with $i<p$ correspond to the faces of the left factor, and those
with $i\geq p$ correspond to the faces of the right factor; by the Koszul sign rule, the latter
carry in $\Tot$ the extra sign $(-1)^{p+r}$, while $(-1)^{i}$ becomes $(-1)^{i-p}$. Since in
this case $q$ decreases by one, the sign $(-1)^{r(q+1)}$ compensates exactly this difference.
Hence $\varphi^{r}$ commutes with the differentials, and it is an isomorphism with inverse
induced by
 \begin{align*}
     (1 \otimes  & x_1 \otimes \cdots \otimes x_{p-1} \otimes 1) \otimes_A (a \otimes x_{p+1} \otimes \cdots \otimes x_{m} \otimes 1) \\
     & \mapsto (-1)^{r(q+1)} 1 \otimes x_1 \otimes \cdots \otimes x_{p-1} \otimes a t \otimes x_{p+1} \otimes \cdots \otimes x_{m} \otimes 1.
\end{align*}
The total complex of the tensor product over $A$ of two projective bimodule resolutions of $A$
is again a projective bimodule resolution of $A\otimes_A A=A$. Since $\Omega^0_*(A)=\nCA{*}$ is
a projective $A$-bimodule resolution of $A$, the last statement follows by induction on $r$.
\end{proof}

\begin{corollary}\label{c: iterated tensor description}
For every $r\geq 0$, there is an isomorphism of complexes
 \( \Theta^r_*:\Omega^r_*(A) \to \mTA{r}{*}\)
 given as follows: if
    \[
    \mathbf x=
    1 \otimes\mathbf a_0\otimes b_1t\otimes\mathbf a_1
    \otimes\cdots\otimes b_rt\otimes\mathbf a_r\otimes 1
    \in \Omega^r_{n}(A),
\]
with \(\mathbf a_i \in \oA^{\otimes n_i}\) for $i=0, \ldots, r$ and $n_0+\cdots+n_r=n-2r$, then
\begin{equation}\label{eq: Theta}
    \Theta^r_n(\mathbf x)
    =(-1)^{\omega(\mathbf{x})}
    \bigl(1\otimes\mathbf a_0\otimes 1\bigr)
    \otimes_A
    \bigl(b_1\otimes\mathbf a_1\otimes 1\bigr)
    \otimes_A\cdots \otimes_A
    \bigl(b_r\otimes\mathbf a_r\otimes 1\bigr),
\end{equation}
where $\omega(\mathbf{x}):= \omega(n_0, \dots, n_r) =\sum_{i=1}^r i(n_i+1)$.
\end{corollary}

\begin{proof} 
Set $\Theta^0:=\id_{\nCA{*}}$ and
$\Theta^{r}:=\bigl(\Theta^{r-1}\otimes_A\id_{\mCA{1}{*}}\bigr)\circ\varphi^{r}$ for $r\geq1$.
Formula \eqref{eq: Theta} follows by induction, since the sign of $\varphi^r$ is
$(-1)^{r(n_r+1)}$, which is the last summand of $\omega(\mathbf x)$.
\end{proof}

\subsection{Contractions}\label{SDR data}
Recall that a strong deformation retract of
complexes in the sense of \cite[p. 81]{EM53}, or SDR for short, from a complex $(X,D)$ onto a complex $(Y,d)$  consists of two morphisms of complexes
$\alpha\colon X\to Y$, $\beta\colon Y\to X$ and a map $h\colon X\to X$ of degree $+1$
such that
\[
\alpha\beta=\id_Y,\qquad \beta\alpha-\id_X=Dh+hD,
\qquad h\beta=0,\quad \alpha h=0,\quad h^2=0 .
\]
Let \(\varepsilon:\nCA{*} \to A\) be the usual augmentation map.
We now construct explicit maps of $A$-bimodules
\[
   \alpha^r: \mTA{r}{*}\longrightarrow \mCA{r}{*},
    \qquad
    \beta^r:\mCA{r}{*} \longrightarrow \mTA{r}{*}, \qquad
{\mathfrak h}^r: \mTA{r}{*} \longrightarrow \mTA{r}{*+1}.\]
Recall that we use the same symbol for a map
and its even shifts. Set \({\alpha}^0= {\beta}^0=\id_{\nCA{*}}\) and \({\mathfrak h}^{0}=0\). We define
\[
\alpha^1:=\varepsilon\otimes_A\id_{\mCA{1}{*}}\colon
\mTA{1}{*}=\Tot\bigl(\nCA{*}\otimes_A \mCA{1}{*}\bigr)\longrightarrow
A\otimes_A \mCA{1}{*}\cong\mCA{1}{*}.
\]
Let
\(
    {\beta}^1:\mCA{1}{*}
    \to
    \operatorname{Tot}(\nCA{*}\otimes_A\mCA{1}{*})
\)
be the standard diagonal map on the normalized Hochschild resolution, see
\cite[Equation~(2.3.3), p.~34]{W19}, that is, the morphism of $A$-bimodules given by
\[
    {\beta}^1(1 \otimes a_1 \otimes \cdots \otimes a_m \otimes 1)
    =
    \sum_{p=0}^m
(1 \otimes a_1 \otimes \cdots \otimes a_p \otimes 1)
    \otimes_A
    (1 \otimes a_{p+1} \otimes \cdots \otimes a_m \otimes 1).
\]
Finally, we define $\mathfrak{h}^1\colon\mTA{1}{*}\to\mTA{1}{*+1}$.
Since $\nCA{p}\otimes_A\mCA{1}{*}
\cong A\otimes\overline{A}^{\otimes p}\otimes\mCA{1}{*}$, the complex
$\mTA{1}{*}$ is a free left $A$-module generated by the elements
\[
z=\bigl(1\otimes a_1\otimes\cdots\otimes a_p\otimes 1\bigr)\otimes_A w \in\mTA{1}{p+s+2},\]
with
$w=b\otimes c_1\otimes\cdots\otimes c_s\otimes c\in\nCA{s}=\mCA{1}{s+2}$. We define $\mathfrak{h}^1$ as the morphism of
left $A$-modules given on these generators by
\begin{equation}\label{eq:h1}
	\mathfrak{h}^1(z):=(-1)^p\sum_{i=0}^{s}
	\bigl(1\otimes a_1\otimes\cdots\otimes a_p\otimes b\otimes c_1\otimes\cdots\otimes c_i\otimes 1\bigr)
	\otimes_A
	\bigl(1\otimes c_{i+1}\otimes\cdots\otimes c_s\otimes c\bigr).
\end{equation}
It is clearly right $A$-linear, so $\mathfrak h^1$ is a morphism of $A$-bimodules.
In other words, $\mathfrak{h}^1(z)$ is obtained from $\beta^1(w)$ by concatenating
$1\otimes a_1\otimes\cdots\otimes a_p$ with the first tensor factor of each summand,
so that the left outer coefficient $b$ of $w$ becomes an entry of this factor.
In particular $\mathfrak{h}^1(z)=0$ whenever $b\in\K 1_A$.
For $r\geq 2$ we define
\begin{align*}
\alpha^r &:= \alpha^1\circ\bigl(\alpha^{r-1}\otimes_A\id_{\mCA{1}{*}}\bigr),\\
\beta^r  &:= \bigl(\beta^{r-1}\otimes_A\id_{\mCA{1}{*}}\bigr)\circ\beta^1,\\
\mathfrak{h}^r &:= \mathfrak{h}^{r-1}\otimes_A\id_{\mCA{1}{*}}
+\bigl(\beta^{r-1}\otimes_A\id_{\mCA{1}{*}}\bigr)\circ\mathfrak{h}^1\circ
\bigl(\alpha^{r-1}\otimes_A\id_{\mCA{1}{*}}\bigr).
\end{align*}
Here $\alpha^{r-1}\otimes_A\id$ maps $\mTA{r}{*}$ to
$\Tot\bigl(\mCA{r-1}{*}\otimes_A \mCA{1}{*}\bigr)\cong\mTA{1}{*}[-2(r-1)]$,
so $\alpha^1$, $\beta^1$ and $\mathfrak{h}^1$ stand for their shifts by
$-2(r-1)$. 

Unwinding the recursion we get the following explicit descriptions of $\alpha^r$ and $\beta^r$.
The map $\alpha^r$ vanishes on every elementary tensor having a nonempty leading block, and
\begin{equation} \label{eq: tilde alpha}
\begin{aligned}
\alpha^r ((b_0\otimes c_0) \otimes_A\cdots \otimes_A (b_{r-1}& \otimes c_{r-1})  \otimes_A (b_r\otimes a_1\otimes\cdots\otimes a_m\otimes c_r)) \\
& = b_0c_0\cdots b_{r-1}c_{r-1}b_r\otimes a_1\otimes\cdots\otimes a_m\otimes c_r.
\end{aligned}
\end{equation}
The map $\beta^r$ is the morphism of $A$-bimodules  that sends $1\otimes a_1\otimes\cdots\otimes a_m\otimes 1$
to the sum of all the ways of splitting the entries $a_1, \dots, a_m$ into $r+1$ consecutive,
possibly empty, blocks:
\begin{equation} \label{eq: tilde beta}
\begin{aligned}
    \beta^r 
    \bigl( & 1 \otimes a_1 \otimes \cdots \otimes a_m \otimes 1\bigr)
    ={}
    \sum_{0\leq p_1\leq\cdots\leq p_r\leq m}
    (1 \otimes a_1 \otimes \cdots \otimes a_{p_1} \otimes 1)\\
    &\otimes_A
    (1 \otimes a_{p_1+1} \otimes \cdots \otimes a_{p_2} \otimes 1)
    \otimes_A\cdots\otimes_A
    (1 \otimes a_{p_r+1} \otimes \cdots \otimes a_m \otimes 1). 
\end{aligned}
\end{equation}

We recall the following well-known result about SDRs.

\begin{lemma}\label{lem:SDR}
Let $X$, $Y$, $Z$ and $W$ be complexes of $A$-bimodules, let
$(\alpha_1,\beta_1,h_1)$ be an SDR of $X$ onto $Y$, and let
$(\alpha_2,\beta_2,h_2)$ be an SDR of $Y$ onto $Z$, all maps being morphisms of $A$-bimodules. Then:
\begin{enumerate}
    \item[(1)] $(\alpha_1\otimes_A\id_W,\ \beta_1\otimes_A\id_W,\ h_1\otimes_A\id_W)$
    is an SDR of $\Tot(X\otimes_A W)$ onto $\Tot(Y\otimes_A W)$;
    \item[(2)] $(\alpha_2\alpha_1,\ \beta_1\beta_2,\ h_1+\beta_1h_2\alpha_1)$
    is an SDR of $X$ onto $Z$.
\end{enumerate}
\end{lemma}

\begin{theorem}\label{t: SDR} For every $r \geq 1$,
\[
    \begin{tikzcd}
        \left(\mCA{r}{*}, d\right)
        &&
        \left(\mTA{r}{*}, D\right)
        \arrow[shift right=2, from=1-3, to=1-1, "{{\alpha}^r}"']
        \arrow[shift right=2, from=1-1, to=1-3, "{{\beta}^r}"']
        \arrow[loop right, distance=3em, start anchor={[yshift=1ex]east}, end anchor={[yshift=-1ex]east}]{}{{{\mathfrak{h}}^r}}
    \end{tikzcd}
\]
is a strong deformation retract.
\end{theorem}

\begin{proof}
Let $r=1$. Only the summand $p=0$ of $\beta^1$ survives $\alpha^1$, so $\alpha^1\beta^1=\id$; $\mathfrak h^1\beta^1=0=(\mathfrak h^1)^2$ because the second factor of every summand of $\beta^1$ and of $\mathfrak h^1$ has left outer coefficient $1$, and $\mathfrak h^1$ vanishes on such tensors; and $\alpha^1\mathfrak h^1=0$ because every summand of $\mathfrak h^1$ has a nonempty  leading block.
The identity $\beta^1\alpha^1-\id=D\mathfrak h^1+\mathfrak h^1D$ is a direct computation on the generators $z$.
For $r\geq2$, apply Lemma \ref{lem:SDR}(1) to the SDR of $\mTA{r-1}{*}$ onto $\mCA{r-1}{*}$ with $W=\mCA{1}{*}$, and then Lemma \ref{lem:SDR}(2) with the (shifted) SDR of $\mTA{1}{*}$ onto $\mCA{1}{*}$; the resulting data are precisely $(\alpha^r,\beta^r,\mathfrak h^r)$.
\end{proof}

We now collect the properties of $\mathfrak h^r$ that will be used below.

\begin{lemma}\label{l: computational tools}
    Let \(r\geq1\).
    \begin{enumerate}
    \item[(1)] Let $0\leq k<r$, and let $\mathbf w\in\mTA{k}{*}$ and $\mathbf z\in\mTA{r-k-1}{*}$ be elementary tensors such that $\mathbf z$ is normalized and the right outer coefficient of the last factor of $\mathbf w$ is $1$. Then
    ${\mathfrak h}^{r}(\mathbf w\otimes_A\mathbf z)={\mathfrak h}^{k}(\mathbf w)\otimes_A\mathbf z$.
    \item[(2)] Let $1\leq k\leq r$ and $b\in A$, and let
    \[
        \mathbf y
        =
        (1\otimes\mathbf a_0\otimes1)
        \otimes_A\cdots\otimes_A(1\otimes\mathbf a_{k-1}\otimes1)\otimes_A
        (b\otimes\mathbf a_k\otimes1)
        \otimes_A\cdots\otimes_A
        (1\otimes\mathbf a_r\otimes1).
    \]
    If $b\in\K1_A$ or $n_0+\cdots+n_{k-2}>0$, then ${\mathfrak h}^{r}(\mathbf y)=0$.
    Otherwise, writing
    \(
        \mathbf a_{k-1}
        =a_1\otimes\cdots\otimes a_p
    \)
    and
    \(
        \mathbf a_k
        =a_{p+1}\otimes\cdots\otimes a_{p+q},
    \)
    \[
    \begin{aligned}
        {\mathfrak h}^{r}(\mathbf y)
        ={}&
        (-1)^p\sum_{s=0}^{q}
        {\beta}^{k-1}
        \bigl(1\otimes a_1\otimes\cdots\otimes a_p\otimes b\otimes a_{p+1}\otimes\cdots\otimes a_{p+s}\otimes1\bigr)\\
        &\quad {}\otimes_A
        \bigl(1\otimes a_{p+s+1}\otimes\cdots\otimes a_{p+q}\otimes1\bigr)\\
        &\quad {}\otimes_A
        (1\otimes\mathbf a_{k+1}\otimes1)
        \otimes_A\cdots\otimes_A
        (1\otimes\mathbf a_r\otimes1).
    \end{aligned}
    \]
    In particular, $\mathfrak h^r$ vanishes on normalized tensors.
    \end{enumerate}
\end{lemma}

\begin{proof}
Since $(a\otimes\mathbf u\otimes c)\otimes_A(b\otimes\mathbf v\otimes c')=a\bigl((1\otimes\mathbf u\otimes1)\otimes_A(cb\otimes\mathbf v\otimes c')\bigr)$, \eqref{eq:h1} shows that $\mathfrak h^1$ vanishes on such a tensor whenever $cb\in\K1_A$. We use the recursive definition of $\mathfrak h^r$.

(1) We proceed by induction on $r-k$. Write $\mathbf z=\mathbf z'\otimes_A\mathbf z''$, where $\mathbf z''$ is the last factor of $\mathbf z$ (if $r-k=1$, then $\mathbf z=\mathbf z''$ and $\mathbf w\otimes_A\mathbf z'=\mathbf w$). Then
\[
\mathfrak h^r(\mathbf w\otimes_A\mathbf z)=\mathfrak h^{r-1}(\mathbf w\otimes_A\mathbf z')\otimes_A\mathbf z''+(\beta^{r-1}\otimes_A\id)\,\mathfrak h^1\bigl(\alpha^{r-1}(\mathbf w\otimes_A\mathbf z')\otimes_A\mathbf z''\bigr).
\]
By \eqref{eq: tilde alpha}, the right outer coefficient of $\alpha^{r-1}(\mathbf w\otimes_A\mathbf z')$ is that of the last factor of $\mathbf w\otimes_A\mathbf z'$, which is $1$; since the left outer coefficient of $\mathbf z''$ is also $1$, the second summand vanishes, and we conclude by induction.

(2) If $k<r$, then $\mathfrak h^r(\mathbf y)=\mathfrak h^k(\mathbf y_0\otimes_A\cdots\otimes_A\mathbf y_k)\otimes_A\mathbf y_{k+1}\otimes_A\cdots\otimes_A\mathbf y_r$ by (1), so we may assume that $k=r$. Write $\mathbf y=\mathbf y'\otimes_A(b\otimes\mathbf a_r\otimes1)$. Since $\mathbf y'$ is normalized, $\mathfrak h^{r-1}(\mathbf y')=0$ by induction on $r$ (recall that $\mathfrak h^0=0$), hence
\(
\mathfrak h^r(\mathbf y)=(\beta^{r-1}\otimes_A\id)\,\mathfrak h^1\bigl(\alpha^{r-1}(\mathbf y')\otimes_A(b\otimes\mathbf a_r\otimes1)\bigr).
\)
By \eqref{eq: tilde alpha}, $\alpha^{r-1}(\mathbf y')=0$ if $n_0+\cdots+n_{r-2}>0$, and $\alpha^{r-1}(\mathbf y')=1\otimes\mathbf a_{r-1}\otimes1$ otherwise. The statement now follows from \eqref{eq:h1}.
\end{proof}

\subsection{The vertical differential}\label{subsect: vertical}

Using the isomorphisms $\Theta^r_*$ of Corollary~\ref{c: iterated tensor description} and the vertical maps
$\gamma^r_*\colon\Omega^r_*(A)\to\Omega^{r+1}_*(A)$, we define the vertical maps
\[
\nu^r_*:=\Theta^{r+1}_*\circ\gamma^r_*\circ(\Theta^r_*)^{-1}\colon
\mTA{r}{*}\longrightarrow\mTA{r+1}{*}.
\]
Thus the maps $\Theta^r$ assemble into an isomorphism between the double complex $(\Omega(A),\partial,\gamma)$ and the double complex
\[
    \mTA{}{}=\bigl(\mTA{r}{p},D_p^r,\nu_p^r\bigr)_{p\geq2r\geq0},
\]
where $D^0=d$ and, for $r \geq 1$, $D^r$ is the differential of $\mTA{r}{*}=\Tot\bigl(\mTA{r-1}{*}\otimes_A \mCA{1}{*} \bigr)$; in particular $D^2=0$, $\nu^2=0$ and $D\nu+\nu D=0$.
For an elementary tensor
\(\mathbf x=\mathbf x_0\otimes_A\cdots\otimes_A\mathbf x_r\),
with \(\mathbf x_i\in\nCA{n_i}\), we have
\begin{equation}\label{eq: horizontal differential on T}
    D(\mathbf x)=\sum_{i=0}^r
    (-1)^{n_0+\cdots+n_{i-1}}
    \mathbf x_0\otimes_A\cdots\otimes_A d(\mathbf x_i)
    \otimes_A\cdots\otimes_A\mathbf x_r.
\end{equation}
Its first rows and columns have the following form:
\[
\begin{tikzcd}[column sep=2.5em,row sep=2.5em]
{\mTA{0}{0}}
    & {\mTA{0}{1}} \arrow[l,"D"']
    & {\mTA{0}{2}} \arrow[l,"D"'] \arrow[d,"\nu"]
    & {\mTA{0}{3}} \arrow[l,"D"'] \arrow[d,"\nu"]
    & {\mTA{0}{4}} \arrow[l,"D"'] \arrow[d,"\nu"]
    & {\mTA{0}{5}} \arrow[l,"D"'] \arrow[d,"\nu"]
    \\
{}
    & {}
    & {\mTA{1}{2}}
    & {\mTA{1}{3}} \arrow[l,"D"']
    & {\mTA{1}{4}} \arrow[l,"D"'] \arrow[d,"\nu"]
    & {\mTA{1}{5}} \arrow[l,"D"'] \arrow[d,"\nu"]
    \\
{}
    & {}
    & {}
    & {}
    & {\mTA{2}{4}}
    & {\mTA{2}{5}} \arrow[l,"D"']
\end{tikzcd}
\]
Its total degree is $n=p-r$; consequently,
\(\operatorname{Tot}_n(\mTA{}{})=
\bigoplus_{r = 0}^{n}\mTA{r}{n+r}\), with total differential $D+\nu$.

Let $\mathcal{F} \colon\nCA{*}\to\mTA{1}{*}=\Tot\bigl(\nCA{*}\otimes_A\mCA{1}{*}\bigr)$
be the morphism of graded $A$-bimodules such that $\mathcal{F}_0=\mathcal{F}_1=0$ and,
for $m\geq2$ and $x=a\otimes a_1\otimes\cdots\otimes a_m\otimes c$,
\begin{equation}\label{eq: mathcal Fm}
	\mathcal{F}_m(x)=\sum_{i=1}^{m-1}
	\bigl(a\otimes a_1\otimes\cdots\otimes a_{i-1}\otimes f(a_i\otimes a_{i+1})\bigr)
	\otimes_A
	\bigl(1\otimes a_{i+2}\otimes\cdots\otimes a_m\otimes c\bigr).
\end{equation}

\begin{proposition}\label{p: nu formula}
The vertical differentials
$\nu^r_p \colon \mTA{r}{p}\longrightarrow\mTA{r+1}{p}$
are given by
\begin{equation}\label{eq: vertical differential on T}
    \nu^r_p
    =(-1)^{p-r}\sum_{i=0}^r(-1)^i
    \id^{\otimes_A i}\otimes_A\mathcal F
    \otimes_A\id^{\otimes_A(r-i)}.
\end{equation}
\end{proposition}

\begin{proof}
    Let \(\mathbf x=\mathbf x_0\otimes_A\cdots\otimes_A\mathbf x_r\in\mTA{r}{p}\), with
    \(\mathbf x_i=a_i\otimes\mathbf a_i\otimes c_i\in\nCA{n_i}\),
    \(\mathbf a_i=a_{i,1}\otimes\cdots\otimes a_{i,n_i}\) and $n:=n_0+\cdots+n_r=p-2r$. By \eqref{eq: Theta},
    \[
        (\Theta^r)^{-1}(\mathbf x)
        =(-1)^{\omega(n_0,\ldots,n_r)}
        a_0\otimes\mathbf a_0\otimes(c_0a_1)t
        \otimes\mathbf a_1\otimes\cdots\otimes(c_{r-1}a_r)t
        \otimes\mathbf a_r\otimes c_r.
    \]
    The map $\gamma$ only acts on two consecutive entries $a_{i,q}\otimes a_{i,q+1}$ of a block $\mathbf a_i$; it replaces them by \(f(a_{i,q}\otimes a_{i,q+1})t\) with the sign $(-1)^{s}$, where $s=n_0+\cdots+n_{i-1}+i+q$ is the position of $a_{i,q}$.
    Applying $\Theta^{r+1}$, which splits the block $\mathbf a_i$ into blocks of lengths $q-1$ and $n_i-q-1$, we obtain the summand of $\id^{\otimes_A i}\otimes_A\mathcal F\otimes_A\id^{\otimes_A(r-i)}(\mathbf x)$ corresponding to $q$, with the sign $(-1)^{\kappa}$, where, modulo $2$,
    \begin{align*}
    \kappa&=\omega(n_0,\ldots,n_r)+s+\omega(n_0,\ldots,n_{i-1},q-1,n_i-q-1,n_{i+1},\ldots,n_r)\\
    &\equiv i(n_i+1)+iq+(i+1)(n_i-q)+\textstyle\sum_{j>i}(n_j+1) + \textstyle\sum_{j<i}n_j+i+q \\
    &\equiv\textstyle\sum_{j<i}n_j+n_i+\sum_{j>i}(n_j+1)= n+r-i\equiv p-r-i.
    \end{align*} 
\end{proof} 
Both differentials of $\mTA{}{}$ satisfy a Leibniz rule with respect to the tensor product over $A$.
\begin{lemma}[Leibniz rules for $D$ and $\nu$]\label{r: decomposing nu}
    Let \(\mathbf{x}\in\mTA{r}{p}\) and \(\mathbf{y}\in\mTA{s}{q}\) be elementary tensors, so that \(\mathbf x \otimes_A \mathbf y \in \mTA{r+s+1}{p+q+2}\). Then
    \begin{align*}
            D(\mathbf x \otimes_A \mathbf y)
            &=D(\mathbf x) \otimes_A \mathbf y
            + (-1)^{p}\mathbf x \otimes_A D(\mathbf y),\\
            \nu(\mathbf x \otimes_A \mathbf y)
            &=(-1)^{q-s+1}\nu(\mathbf x) \otimes_A \mathbf y
            + (-1)^{p}\mathbf x \otimes_A \nu(\mathbf y).
    \end{align*}
\end{lemma}
\begin{proof}
The first formula follows from \eqref{eq: horizontal differential on T}, since the length of $\mathbf x$ is $p-2r\equiv p$.
By \eqref{eq: vertical differential on T}, the summands of $\nu(\mathbf x\otimes_A\mathbf y)$ in which $\mathcal F$ acts on a factor of $\mathbf x$ add up to $(-1)^{(p+q+2)-(r+s+1)}(-1)^{p-r}\nu(\mathbf x)\otimes_A\mathbf y$, and the remaining ones add up to $(-1)^{(p+q+2)-(r+s+1)}(-1)^{r+1}(-1)^{q-s}\mathbf x\otimes_A\nu(\mathbf y)$.
\end{proof}

\subsection{The perturbation lemma}\label{subsect: perturbation lemma}
Consider the double complex
\[
    \mCA{}{}
    :=
    \bigl(\mCA{r}{p},d_p^r,0\bigr)_{p\geq2r\geq0},
    \qquad
    \mCA{r}{p}=\nCA{p-2r},
\]
whose rows are the complexes $\mCA{r}{*}$ and whose vertical differential is zero, so that $\Tot_n(\mCA{}{})=\bigoplus_{r}\mCA{r}{n+r}$.
Since the maps \(\alpha^r\), \(\beta^r\) and \(\mathfrak h^r\) have bidegrees \((0,0)\), \((0,0)\) and \((1,0)\), respectively, Theorem \ref{t: SDR} shows that \(\alpha=\sum_r\alpha^r\), \(\beta=\sum_r\beta^r\) and \(\mathfrak h=\sum_r\mathfrak h^r\) form an SDR
\[
    (\Tot(\mTA{}{}),D)
    \mathrel{\mathop{\rightleftarrows}^{\alpha}_{\beta}}
    (\Tot(\mCA{}{}),d),
    \qquad
    \mathfrak h: \Tot_n(\mTA{}{})\longrightarrow
    \Tot_{n+1}(\mTA{}{}).
\]
We want to apply the perturbation lemma \cite{C} to these data, with the perturbation $\nu$.
\begin{lemma}\label{l: nu is a small perturbation}
    The vertical differential \(\nu\) is a small perturbation of the horizontal differential \(D\), that is, $\id - \nu \mathfrak{h}$ is invertible.
\end{lemma}
\begin{proof}
    The map \(\nu\mathfrak h\) preserves the total degree and raises the row by one, while \(\Tot_n(\mTA{}{})=\bigoplus_{r=0}^{n}\mTA{r}{n+r}\).
    Hence \((\nu\mathfrak h)^{n+1}=0\) on \(\Tot_n(\mTA{}{})\), and \(\id-\nu\mathfrak h\) is invertible with inverse \(\sum_{s\geq0}(\nu\mathfrak h)^s\).
\end{proof}
By Lemma~\ref{l: nu is a small perturbation} and the perturbation lemma \cite{C},
we obtain an SDR
\begin{equation}
    \label{eq: original perturbation}
    \begin{tikzcd}
        \left(\Tot(\mCA{}{}), d + \Gamma\right)
        &&
        \Bigl(\Tot(\mTA{}{}), D + \nu\Bigr)
        \arrow[shift right=2, from=1-3, to=1-1, "{\alpha+\alpha\nabla\mathfrak{h}}"']
        \arrow[shift right=2, from=1-1, to=1-3, "{\beta+\mathfrak{h}\nabla\beta}"']
        \arrow[loop right, distance=3em, start anchor={[yshift=1ex]east}, end anchor={[yshift=-1ex]east}]{}{{\mathfrak{h}+\mathfrak{h}\nabla\mathfrak{h}}}
    \end{tikzcd}
\end{equation}
where
\begin{equation}\label{eq: nabla and Gamma}
    \nabla
    :=
    (\id-\nu\mathfrak{h})^{-1}\nu
    =
    \sum_{j\geq 0}(\nu\mathfrak{h})^j\nu,
    \qquad
    \Gamma:=\alpha\nabla\beta.
\end{equation}
We define
\[
    \nabla^{(s)}:=(\nu\mathfrak{h})^{s}\nu
    \text{ and }
    \Gamma^{(s)}:=\alpha\nabla^{(s)}\beta.
\]
Thus \(\Gamma^{(s)}\) is the following composition
\[
    \begin{tikzcd}[column sep=small]
	{\mCA{r}{p}} & {\mTA{r}{p}} & {\mTA{r+1}{p+1}} & {\mTA{r+2}{p+2}} & {\mTA{r+s}{p+s}} & \\
	& {\mTA{r+1}{p}} & {\mTA{r+2}{p+1}} & {\mTA{r+3}{p+2}} & {\mTA{r+s+1}{p+s}} & {\mCA{r+s+1}{p+s}}
	\arrow["\beta", from=1-1, to=1-2]
	\arrow["\nu"', from=1-2, to=2-2]
	\arrow["\nu"', from=1-3, to=2-3]
	\arrow["\nu"', from=1-4, to=2-4]
	\arrow["\nu"', from=1-5, to=2-5]
	\arrow["{\mathfrak{h}}", from=2-2, to=1-3]
	\arrow["{\mathfrak{h}}", from=2-3, to=1-4]
	\arrow[squiggly, from=2-4, to=1-5]
	\arrow["\alpha", from=2-5, to=2-6]
\end{tikzcd}
\]
For fixed bidegree \((p,r)\), we write
\[
    \Gamma^{(s)}_{p,-r}
    :=\left.\Gamma^{(s)}\right|_{\mCA{r}{p}}:
    \mCA{r}{p}\longrightarrow\mCA{r+s+1}{p+s}.
\]

\begin{lemma}\label{l: basic computation of h nu}
Let
\[
    \mathbf y
    =
    (1\otimes\mathbf a_0\otimes1)
    \otimes_A\cdots\otimes_A
    (1\otimes\mathbf a_r\otimes1)
    \in\mTA{r}{p}
\]
be a normalized tensor. If $\mathbf y$ has length $0$, or if its first nonempty block has length $1$, then $\mathfrak h^{r+1}\nu_p^r(\mathbf y)=0$. If its first nonempty block $\mathbf a_k$ has length $n_k\geq2$, then
\begin{equation} \label{eq: basic computation of h nu}
\begin{aligned}
    &\mathfrak h^{r+1}\nu_p^r(\mathbf y)
    =
    (-1)^{p-r+k-1}
    \sum_{q=1}^{n_k-1}
    \sum_{\ell=0}^{n_k-q-1}
    (-1)^{q}\\
    &\qquad\beta^k
    \Bigl(
        1\otimes\mathbf a_k^{[1:q-1]}
        \otimes f(a_{k,q}\otimes a_{k,q+1})
        \otimes\mathbf a_k^{[q+2:q+\ell+1]}
        \otimes1
    \Bigr)\\
    &\qquad\otimes_A
    \bigl(1\otimes\mathbf a_k^{[q+\ell+2:n_k]}\otimes1\bigr)
    \otimes_A
    (1\otimes\mathbf a_{k+1}\otimes1)
    \otimes_A\cdots\otimes_A
    (1\otimes\mathbf a_r\otimes1).
\end{aligned}
\end{equation}
In particular, $\mathfrak h\nu$ maps normalized tensors to linear combinations of normalized tensors, and it lowers the length by one.
\end{lemma}

\begin{proof} 
By \eqref{eq: vertical differential on T}, $\nu_p^r(\mathbf y)$ is the sum, over $0\leq i\leq r$, of the tensors obtained from $\mathbf y$ by applying $(-1)^{p-r+i}\mathcal F_{n_i}$ to its factor $1\otimes\mathbf a_i\otimes1$, and the summands with $n_i\leq 1$ vanish because $\mathcal F_0=\mathcal F_1=0$.
In particular, $\nu(\mathbf y)=0$ if $\mathbf y$ has length $0$. Otherwise, let $k$ be the index of the first nonempty block of $\mathbf y$, so that the summands with $i<k$ vanish.
Writing the coefficient $f(a_{i,q}\otimes a_{i,q+1})$ produced by $\mathcal F$ as the left outer coefficient of the next factor, each summand with $i\geq k$ is normalized except for the left outer coefficient of the factor $i+1$.
If $i>k$, the nonempty block $\mathbf a_k$ lies before the factor $i$, so $\mathfrak h$ kills the summand by Lemma \ref{l: computational tools}(2); in particular, $\mathfrak h\nu(\mathbf y)=0$ if $n_k=1$, since then the summand with $i=k$ vanishes as well.
If $i=k$ and $n_k\geq2$, Lemma \ref{l: computational tools}(2), applied to the blocks $\mathbf a_k^{[1:q-1]}$ and $\mathbf a_k^{[q+2:n_k]}$, gives the summand of \eqref{eq: basic computation of h nu} corresponding to $q$, with sign $(-1)^{p-r+k}(-1)^{q-1}$.
\end{proof}

\begin{lemma}\label{l: recursive h nu}
    Let \(\mathbf w\in\mTA {r_{\mathbf{w}}}{p_{\mathbf w}}\) and \(\mathbf z\in\mTA{r_{\mathbf z}}{p_{\mathbf z}}\) be normalized tensors, and assume that \(\mathbf w\) has positive length. Then, for every \(s\geq0\),
    \[
        (\mathfrak h\nu)^s(\mathbf w\otimes_A\mathbf z)
        =
        (-1)^{s(p_{\mathbf z}-r_{\mathbf z}+1)}
        (\mathfrak h\nu)^s(\mathbf w)\otimes_A\mathbf z.
    \]
\end{lemma}

\begin{proof}
    By Lemma \ref{l: basic computation of h nu}, $\mathfrak h\nu(\mathbf w)$ is a linear combination of normalized tensors of length one less than $\mathbf w$, and it vanishes if $\mathbf w$ has length one. Hence it suffices to prove the case $s=1$.
    By Lemma \ref{r: decomposing nu},
    $\nu(\mathbf w\otimes_A\mathbf z)=(-1)^{p_{\mathbf z}-r_{\mathbf z}+1}\nu(\mathbf w)\otimes_A\mathbf z+(-1)^{p_{\mathbf w}}\mathbf w\otimes_A\nu(\mathbf z)$.
    The summands of $\mathbf w\otimes_A\nu(\mathbf z)$ are normalized except for one coefficient located after the nonempty blocks of $\mathbf w$, so they are killed by $\mathfrak h$ by Lemma \ref{l: computational tools}(2). On the other hand, $\mathfrak h(\nu(\mathbf w)\otimes_A\mathbf z)=\mathfrak h\nu(\mathbf w)\otimes_A\mathbf z$ by Lemma \ref{l: computational tools}(1), since $\mathbf z$ is normalized and the last factor of every summand of $\nu(\mathbf w)$ has right outer coefficient $1$.
\end{proof}

\begin{lemma}\label{l: vanishing criterion for alpha nu h nu}
Let \(s\geq0\), and let \(\mathbf x\in\mTA{r}{p}\) be a normalized tensor
satisfying one of the following conditions:
\begin{enumerate}[(i)]
    \item $\mathbf x$ has at least two nonempty leading blocks;
    \item $\mathbf x$ has exactly one nonempty leading block, and its length is different from $s+2$.
\end{enumerate}
Then
\(
    \alpha\nu(\mathfrak h\nu)^s(\mathbf x)=0.
\)
\end{lemma}

\begin{proof}
By \eqref{eq: tilde alpha}, $\alpha$ vanishes on every normalized tensor having a nonempty leading block.
Let $N$ be the subspace spanned by the normalized tensors having at least two nonempty leading blocks. By \eqref{eq: basic computation of h nu}, $\mathfrak h\nu(N)\subseteq N$: in each summand, the blocks after the $k$-th one are unchanged, and $\beta^k$ is applied to a tensor containing the entry $f(a_{k,q}\otimes a_{k,q+1})$, so it produces a nonempty leading block. Moreover $\alpha\nu(N)=0$, since $\nu$ modifies only one block. This proves the statement under condition (i).

Assume now that $\mathbf x$ has exactly one nonempty leading block, of length $d$. By \eqref{eq: basic computation of h nu}, every summand of $\mathfrak h\nu(\mathbf x)$ either lies in $N$ or has exactly one nonempty leading block, of length $d-1$. By induction, modulo $N$, $(\mathfrak h\nu)^s(\mathbf x)$ is a linear combination of normalized tensors with exactly one nonempty leading block, of length $d-s$ (and it is zero if $d\leq s$).
Finally, if $\mathbf y$ is a normalized tensor with exactly one nonempty leading block, then $\alpha\nu(\mathbf y)=0$ unless this block has length $2$: the summands of $\nu(\mathbf y)$ in which $\mathcal F$ acts on another block keep this leading block, and if $\mathcal F$ acts on it we obtain two leading blocks of total length two less. Hence $\alpha\nu(\mathfrak h\nu)^s(\mathbf x)=0$ unless $d-s=2$.
\end{proof}

\begin{proposition}\label{p: explicit computation of Gamma s}
    Let \(p\geq 2r\), put \(m=p-2r\) and \(n=p-r\), and let
    \(
        \mathbf x=1\otimes a_1\otimes\cdots\otimes a_m\otimes1
        \in\mCA{r}{p}=\nCA{m}
    \)
   and \(s\geq0\). If \(m<s+2\), then \(\Gamma_{p,-r}^{(s)}(\mathbf x)=0\); otherwise,
    \begin{equation}\label{eq: explicit computation of Gamma s}
        \Gamma_{p,-r}^{(s)}(\mathbf x)
        =
        c_{p,-r}^{(s)}\,
        f^{\langle s+1\rangle}(a_1\otimes\cdots\otimes a_{s+2})
        \otimes a_{s+3}\otimes\cdots\otimes a_m\otimes1,
    \end{equation}
    where $f^{\langle s+1\rangle}$ is defined in \eqref{eq: f s} and, for $k,q \geq 0$,
    \begin{equation}\label{eq: coefficients of Gamma s}
        c_{p,-r}^{(s)}
        =
        \begin{cases}
            (-1)^n\displaystyle\binom{k+q}{q},
            & s=2q\text{ and }r=2k,\\[8pt]
            0,
            & s=2q\text{ and }r=2k+1,\\[6pt]
            \displaystyle\binom{k+q+1}{q+1},
            & s=2q+1\text{ and }r\in\{2k,2k+1\}.
        \end{cases}
    \end{equation}
\end{proposition}

\begin{proof}
    By definition, $\Gamma^{(s)}_{p,-r}$ is the composition
    \[
        \mCA{r}{p}
        \xrightarrow{\ \beta^r \ }
        \mTA{r}{p}
        \xrightarrow{\ (\mathfrak h\nu)^s\ }
        \mTA{r+s}{p+s}
        \xrightarrow{\ \nu\ }
        \mTA{r+s+1}{p+s}
        \xrightarrow{\ \alpha\ }
        \mCA{r+s+1}{p+s}
        =\nCA{m-s-2},
    \]
    so $\Gamma_{p,-r}^{(s)}(\mathbf x)=0$ if $m<s+2$. Assume $m\geq s+2$, and put
    \[
        \mathbf v:=1\otimes a_1\otimes\cdots\otimes a_{s+2}\otimes1,
        \qquad
        \mathbf w:=1\otimes a_{s+3}\otimes\cdots\otimes a_m\otimes1,
    \]
    \[
        \mathbf v_j
        :=
        1\otimes a_1\otimes\cdots\otimes a_{j-1}\otimes f(a_j\otimes a_{j+1})
        \otimes a_{j+2}\otimes\cdots\otimes a_{s+2}\otimes1
    \]
    for $1\leq j\leq s+1$. By \eqref{eq: tilde beta} and Lemma~\ref{l: vanishing criterion for alpha nu h nu}, modulo the kernel of $\alpha\nu(\mathfrak h\nu)^s$ we may replace $\beta^{r}(\mathbf x)$ by
    \[
        \sum_{i=0}^{r-1}\mathbf z_i+\mathbf z_r,
        \qquad
        \mathbf z_i:=
        \mathfrak u^{\otimes_A i}
        \otimes_A\mathbf v
        \otimes_A\mathfrak u^{\otimes_A(r-i-1)}
        \otimes_A\mathbf w\ \ (i<r),
        \qquad
        \mathbf z_r:=
        \mathfrak u^{\otimes_A r}
        \otimes_A\mathbf x
    \]
    where $\mathfrak u=1\otimes1$.

    \emph{Case $s=0$.} Only the summand of $\nu(\mathbf z_i)$ in which $\mathcal F$ acts on the factor $i$ and produces $f(a_1\otimes a_2)$ survives $\alpha$, so
    \(
        \Gamma_{p,-r}^{(0)}(\mathbf x)
        =\sum_{i=0}^r
        (-1)^{n+i}
        f(a_1\otimes a_2)\otimes a_3\otimes\cdots\otimes a_m\otimes1,
    \)
    which is $(-1)^n f(a_1\otimes a_2)\otimes a_3\otimes\cdots\otimes a_m\otimes1$ if $r$ is even and $0$ if $r$ is odd.

    \emph{Case $s>0$.} We claim that, for $0\leq i\leq r$ and modulo the kernel of $\alpha\nu(\mathfrak h\nu)^{s-1}$,
    \begin{equation}\label{eq: first recursive reduction for Gamma}
        \mathfrak h\nu(\mathbf z_i)
        \equiv
        (-1)^{n+i-1}\sum_{j=1}^{s+1}(-1)^{j}\,
        \beta^i(\mathbf v_j)
        \otimes_A\mathfrak u^{\otimes_A(r-i)}
        \otimes_A\mathbf w .
    \end{equation}
    Indeed, the summands of $\nu(\mathbf z_i)$ in which $\mathcal F$ acts on $\mathbf w$ are killed by $\mathfrak h$ (Lemma \ref{l: computational tools}(2)). 
    For the remaining ones, \eqref{eq: basic computation of h nu} applies with $k=i$; by Lemma \ref{l: vanishing criterion for alpha nu h nu}, a summand survives only if it has a unique nonempty leading block, of length $s+1$. 
    Since the entry $f(a_q\otimes a_{q+1})$ lies in a leading block, this forces the block 
    $\mathbf a_i^{[q+\ell+2:n_i]}$ 
    to be equal to $\mathbf w$ (if $i=r$) or empty (if $i<r$), that is, $\ell=s+1-q$. This gives \eqref{eq: first recursive reduction for Gamma}, with $j=q$.

  Now fix $i$ and $j$, and let $\mathbf z:=\mathfrak u^{\otimes_A(r-i)}\otimes_A\mathbf w$, so that $p_{\mathbf z}-r_{\mathbf z}+1 = m-s-2+r-i+1 = n-s-1-i$.
  Each summand of $\mathbf Y:=\beta^i(\mathbf v_j)$ is normalized of positive length, so by Lemma \ref{l: recursive h nu}, Lemma \ref{r: decomposing nu} and \eqref{eq: tilde alpha}, which gives $\alpha(\mathbf Y'\otimes_A\mathbf z)=\alpha\bigl(\alpha(\mathbf Y')\otimes_A\mathbf z\bigr)$,
    \begin{align*}
        \alpha\nu(\mathfrak h\nu)^{s-1}(\mathbf Y\otimes_A\mathbf z)
        &=(-1)^{s(n-s-1-i)}\,\alpha\bigl(\alpha\nu(\mathfrak h\nu)^{s-1}(\mathbf Y)\otimes_A\mathbf z\bigr)\\
        &=(-1)^{s(n-s-1-i)}\,\alpha\bigl(\Gamma^{(s-1)}_{s+1+2i,-i}(\mathbf v_j)\otimes_A\mathbf z\bigr);
    \end{align*}
    here we used that the summand $\mathbf Y'\otimes_A\nu(\mathbf z)$ of $\nu(\mathbf Y'\otimes_A\mathbf z)$ is killed by $\alpha$, because $\mathbf Y'=(\mathfrak h\nu)^{s-1}(\mathbf Y)$ has positive length.
    By induction, $\Gamma^{(s-1)}_{s+1+2i,-i}(\mathbf v_j)=c^{(s-1)}_{s+1+2i,-i}\,f^{\langle s\rangle}(\mathbf v_j)\otimes1$, where $f^{\langle s\rangle}(\mathbf v_j)$ denotes $f^{\langle s\rangle}$ evaluated at the $s+1$ entries of $\mathbf v_j$, so that
    \[
    \alpha\bigl(\Gamma^{(s-1)}_{s+1+2i,-i}(\mathbf v_j)\otimes_A\mathbf z\bigr)=c^{(s-1)}_{s+1+2i,-i}\,f^{\langle s\rangle}(\mathbf v_j)\otimes a_{s+3}\otimes\cdots\otimes a_m\otimes1.
    \]
    Since $\sum_j(-1)^{j-1}f^{\langle s\rangle}(\mathbf v_j)=f^{\langle s+1\rangle}(a_1\otimes\cdots\otimes a_{s+2})$ and
    \[(-1)^{n+i-1+j+s(n-s-1-i)}=(-1)^{n(s+1)}(-1)^{i(s+1)}(-1)^{j-1},\]
    we get \eqref{eq: explicit computation of Gamma s}
    with
    \[
        c^{(s)}_{p,-r}=(-1)^{n(s+1)}\sum_{i=0}^{r}(-1)^{i(s+1)}c^{(s-1)}_{s+1+2i,-i}.
    \]
    It remains to solve this recursion, with the initial values given by the case $s=0$. 
Write $c^{(s)}_{p,-r}=(-1)^{n(s+1)}e_s(r)$; this is consistent, since the case $s=0$
and the recursion show, by induction on $s$, that $(-1)^{n(s+1)}c^{(s)}_{p,-r}$ depends only on $r$ and $s$.
    Since $(s+1+i)s\equiv is \pmod 2$, we have $c^{(s-1)}_{s+1+2i,-i}=(-1)^{is}e_{s-1}(i)$, and we obtain
    \[
        e_s(r)=\sum_{i=0}^r(-1)^i e_{s-1}(i),
        \qquad
        e_{-1}(r):=1.
    \]
For the generating series $P_s(z):=\sum_{r\geq0}e_s(r)z^r$ this reads $P_s(z)=P_{s-1}(-z)/(1-z)$ (dividing by $1-z$ takes partial sums of the coefficients), with $P_{-1}(z)=1/(1-z)$; hence
\[
    P_{2q}(z)=\frac{1}{(1-z^2)^{q+1}},
    \qquad
    P_{2q+1}(z)=\frac{1}{(1-z)(1-z^2)^{q+1}}.
\]
The coefficient of $z^r$ in $P_{2q}$ is $\binom{k+q}{q}$ if $r=2k$, and $0$ if $r$ is odd; the coefficient of $z^r$ in $P_{2q+1}$ is $\sum_{\ell=0}^{\lfloor r/2\rfloor}\binom{\ell+q}{q}=\binom{\lfloor r/2\rfloor+q+1}{q+1}$. This is \eqref{eq: coefficients of Gamma s}.
\end{proof}

\subsection{The small complex}\label{subsect: HH Af M}
Let $M$ be an $A$-bimodule, viewed as an $A_f$-bimodule via $\pi$. By Proposition \ref{p: adjunction}, the isomorphisms $\Theta^r$ and the SDR \eqref{eq: original perturbation}, the cohomology $\HH^*_\K(A_f,M)$ is the cohomology of the complex obtained by applying $\Hom_{A^e}(-,M)$ to $(\Tot(\mCA{}{}),d+\Gamma)$. Since $\Tot_n(\mCA{}{})=\bigoplus_r\mCA{r}{n+r}$ and $\Hom_{A^e}(\mCA{r}{p},M)=\overline C^{\,p-2r}_\K(A,M)$, this complex is
\begin{equation}\label{eq: small complex}
    \mathcal K^n(M):= \bigoplus_{r=0}^{n}\overline C^{\,n-r}_\K(A,M),
    \qquad
    \delta:=\dot d+\dot\Gamma,
\end{equation}
where the summand indexed by $r$ is called the \emph{row} $r$, $\dot d$ is the Hochschild differential on each row, and, by Proposition \ref{p: explicit computation of Gamma s}, $\dot\Gamma=\sum_{s\geq0}\dot\Gamma^{(s)}$, where $\dot\Gamma^{(s)}$ maps the row $r+s+1$ to the row $r$ and is given by
\begin{equation}\label{eq: dual Gamma}
    \dot\Gamma^{(s)}(g)=c^{(s)}_{p,-r}\, f^{\langle s+1\rangle}\cup g,
    \qquad
    g\in \overline C^{\,m-s-2}_\K(A,M),\quad m=p-2r.
\end{equation}
We have proved:

\begin{theorem}\label{HH sobre k con M general}
For any $A$-bimodule $M$ there is an isomorphism $\HH^n_\K(A_f,M)\cong H^n(\mathcal K(M),\delta)$ for all $n\geq0$.
\end{theorem}

\begin{corollary}\label{c: spectral sequence of H Af A}
Let $M$ be an $A$-bimodule. The filtration of $\mathcal K(M)$ by rows gives a convergent spectral sequence
\[
    E_1^{r,p}
    \cong
    \HH_{\K}^{p-2r}(A,M)
    \Longrightarrow
    \HH_{\K}^{p-r}(A_f,M),
    \qquad
    d_s\colon E_s^{r,p}
    \longrightarrow E_s^{r-s,\,p-s+1},
\]
where $r$ is the row and $p$ the horizontal degree, and $E_s^{r,p}=0$ unless $p\geq 2r\geq 0$.

For \(s\geq 1\), an element of \(E_s^{r,p}\) is represented
by a cochain \(g\in\overline C^{\,p-2r}_\K(A,M)\) in the row $r$, satisfying \(\dot d(g)=0\),
for which there exist cochains
\(
    g_j\in\overline C^{\,p-2r+j}_\K(A,M)
\)
in the row $r-j$, $1\leq j\leq s-1$,
such that
\[
    \dot\Gamma^{(j-1)}(g)
    =
    \dot d(g_j)
    +
    \sum_{i=1}^{j-1}
    \dot\Gamma^{(i-1)}(g_{j-i}),
    \qquad 1\leq j\leq s-1.
\]
For \(1\leq s\leq r\), the differential is given by
\[
    d_s([g]_s)
    =
    \Bigl[
        c^{(s-1)}_{p-s+1,-(r-s)}\,
        f^{\langle s\rangle}\cup g
        -
        \sum_{i=1}^{s-1}
        c^{(i-1)}_{p-s+1,-(r-s)}\,
        f^{\langle i\rangle}\cup g_{s-i}
    \Bigr]_s,
\]
and for \(s>r\) the differential is zero.
In particular,
\[
    d_1([g]_1)
    =
    \begin{cases}
        (-1)^p[f\cup g]_1,
            & r\text{ odd},\\
        0,
            & r\text{ even},
    \end{cases}
\]
and
\[
    d_2([g]_2)
    =
    \left\lfloor\frac r2\right\rfloor
    \bigl[(f\circ f)\cup g\bigr]_2
    \quad (r\geq2).
\]
\end{corollary}

\begin{proof}
Let $X_{r,-p}$ be the component of $\mathcal K(M)$ in the row $r$ and horizontal degree $p$, that is, $X_{r,-p}=\overline C^{\,p-2r}_\K(A,M)$, and set
\( \delta_0:=\dot d \)
and
\(  \delta_i:=\dot\Gamma^{(i-1)}\)
for $i\geq 1$.
Then \(\delta_i\) has bidegree \((-i,i-1)\), and
\((X_{*,*},(\delta_i)_{i\geq 0})\) is a multicomplex
in the sense of \cite[Definition~2.1]{LWZ20}, whose total complex is $(\mathcal K(M),\delta)$.
The filtration by rows is finite in each total degree, so
its spectral sequence converges to
\(\HH_{\K}^*(A_f,M)\) by
Theorem~\ref{HH sobre k con M general}, and $E_1^{r,p}=H^{p-2r}(\overline C^{\,*}_\K(A,M),\dot d)=\HH^{p-2r}_\K(A,M)$.
The description of representatives and the formula for \(d_s\)
follow from \cite[Definition~2.6 and Theorem~2.10]{LWZ20}
and \eqref{eq: dual Gamma}.
The formula for \(d_1\) is the case $s=1$, by \eqref{eq: coefficients of Gamma s}.
For \(d_2\), the general formula gives
\[
    d_2([g]_2)
    =
    \Bigl[
        \left\lfloor\frac r2\right\rfloor
        (f\circ f)\cup g
        -
        \delta_1(g_1)
    \Bigr]_2,
\]
where the condition on $g_1\in\overline C^{\,p-2r+1}_\K(A,M)$ reads \(\delta_1(g)=\dot d(g_1)\).
If \(r\) is odd, then \(g_1\) lies in the even row \(r-1\),
so \(\delta_1(g_1)=0\) by \eqref{eq: coefficients of Gamma s}.
If \(r\) is even, then
\(
    \dot d(g_1)=\delta_1(g)=0,
\)
so \(g_1\) represents a class in \(E_1^{r-1,p-1}\), and
\(\delta_1(g_1)\) represents \(d_1([g_1]_1)\). In either case, the term \(\delta_1(g_1)\) vanishes on the second page.
\end{proof}

The situation becomes much simpler when $f\circ f=0$, since then $f^{\langle s\rangle}=0$ for $s\geq2$.
In this case $\dot\Gamma=\dot\Gamma^{(0)}$ and, by \eqref{eq: coefficients of Gamma s}, $\dot\Gamma$ maps the row $2k+1$ to the row $2k$ by $g\mapsto\pm f\cup g$, and it vanishes on the even rows. Hence $(\mathcal K(M),\delta)=\bigoplus_{k\geq0}\mathcal K_k(M)$, where $\mathcal K_k(M)$ is formed by the rows $2k$ and $2k+1$, and $\mathcal K_k(M)\cong\mathcal K_0(M)[-2k]$ is, up to signs, the mapping cone of $f\cup-\colon\overline C^{\,*-1}_\K(A,M)\to\overline C^{\,*+1}_\K(A,M)$.
For $m\geq0$ let
\[
\Gamma^m_M:=f\cup-\colon\HH^{m-2}_\K(A,M)\to\HH^m_\K(A,M)
\qquad(\Gamma^0_M=\Gamma^1_M=0),
\]
and $\mathcal D^m(M):=\Coker\Gamma^m_M\oplus\Ker\Gamma^{m+1}_M$.

\begin{theorem}\label{HH sobre k con M}
Assume that $f\circ f=0$. For any $A$-bimodule $M$ and $n\geq 0$,
\[
\HH^n_\K(A_f,M)\cong\bigoplus_{k=0}^{\lfloor n/2\rfloor}\mathcal D^{\,n-2k}(M).
\]
More precisely, $H^m(\mathcal K_0(M))$ fits into a natural short exact sequence
\[0\to\Coker\Gamma^m_M\to H^m(\mathcal K_0(M))\to\Ker\Gamma^{m+1}_M\to0.\]
\end{theorem}

\begin{proof}
The row $0$ is a subcomplex of $\mathcal K_0(M)$ with quotient the row $1$, and the connecting morphism of the corresponding long exact sequence is $\pm\Gamma_M$. This gives the short exact sequence, and the first statement follows from $\mathcal K(M)=\bigoplus_k\mathcal K_k(M)$ and $\mathcal K_k(M)\cong\mathcal K_0(M)[-2k]$.
\end{proof}

\begin{remark}\label{r: degeneration}
In terms of Corollary \ref{c: spectral sequence of H Af A}, Theorem \ref{HH sobre k con M} says that, when $f\circ f=0$, the spectral sequence degenerates at $E_2$. Indeed, $\mathcal K(M)$ is then the direct sum of the subcomplexes $\mathcal K_k(M)$, which have only two rows, so $d_s=0$ for $s\geq2$; and, by the formula for $d_1$, $E_2^{2k,p}\cong\Coker\Gamma^{p-4k}_M$ and $E_2^{2k+1,p}\cong\Ker\Gamma^{p-4k}_M$, which are the two summands of $\mathcal D^{n-2k}(M)$ in total degree $n=p-r$.
\end{remark}

\section{The Hochschild cohomology of the \texorpdfstring{$\K$}{k}-algebra \texorpdfstring{$A_f$}{Af}}\label{s: e}
The short exact sequence of \(A_f\)-bimodules
\(
    0 \to J \to A_{f} \to A \to 0
\)
induces the long exact sequence
\[
    \cdots \to \HH_\K^{n}(A_{f}, J)
    \to \HH_\K^{n}(A_{f})
    \to \HH_\K^{n}(A_{f}, A)
    \xrightarrow{e^{n+1}}
    \HH_\K^{n+1}(A_{f}, J) \to \cdots.
\]
Via the bimodule isomorphism \(A\to J\), \(a\mapsto at\), we
identify the target of \(e^{n+1}\) with
\(\HH_\K^{n+1}(A_f,A)\). Since both $J$ and $A$ are $A$-bimodules, Theorem \ref{HH sobre k con M general} describes all the terms of this sequence except $\HH^*_\K(A_f)$; 
in this section we describe the connecting morphism in terms of the small complex $\mathcal K(A)$, that is, we construct a map $\mathfrak e\colon\mathcal K^*(A)\to\mathcal K^{*+1}(A)$, anticommuting with the differentials, that induces $e^{*+1}$ under the isomorphisms $\HH^*_\K(A_f,A)\cong H^*(\mathcal K(A))\cong\HH^*_\K(A_f,J)$. This determines $\HH^*_\K(A_f)$, see Theorem \ref{t: CIA}.

As in Section \ref{subsect:cohom}, we write $g(x_1\otimes\cdots\otimes x_n)$ for the value of a normalized cochain at $1\otimes x_1\otimes\cdots\otimes x_n\otimes1$.
Let \(g\in\overline C_\K^{n}(A_f,A)\), and let $\tilde g\in\overline C_\K^{n}(A_f,A_f)$ be its lift given by $\tilde g(x_1\otimes\cdots\otimes x_n)=g(x_1\otimes\cdots\otimes x_n)+0t$. Writing \(x_i=a_i+b_it\in\overline A_f\), with \( a_i\in\oA\) and \( b_i\in A\), the product \eqref{formula deformacion} gives ${\dot d}\tilde g-\widetilde{{\dot d}g}=\overline e^{\,n}(g)\,t$, where
\begin{align}
    \overline e^{\,n}(g)(x_1\otimes&\cdots\otimes x_{n+1})
    = b_1 g(x_2\otimes\cdots\otimes x_{n+1})
      +f\bigl(a_1\otimes g(x_2\otimes\cdots\otimes x_{n+1})\bigr) \notag\\
    &\quad+(-1)^{n+1} \Bigl( g(x_1\otimes\cdots\otimes x_n)b_{n+1}
      + f\bigl( g(x_1\otimes\cdots\otimes x_n)\otimes a_{n+1}\bigr)\Bigr).
    \label{eq: connecting cochain map}
\end{align}
Hence $\overline e$ anticommutes with the differentials, and \(e^{n+1}\) is induced, under the above identification, by
\(\overline e^{\,n}:\overline C_\K^{n}(A_f,A)\to
\overline C_\K^{n+1}(A_f,A)\).

\subsection{The connecting morphism on \texorpdfstring{$\mathcal T(A)$}{T(A)}}
By \eqref{eq: oC Af decomposition} and Proposition \ref{p: adjunction}, composition with the canonical projection $\oC_n(A_f)\to\Phi(\oC_n(A_f))=\bigoplus_{r}\Omega^r_{n+r}(A)$ gives an isomorphism
\begin{equation}\label{eq: adjunction isomorphism}
    \bigoplus_{r=0}^n
    \Hom_{A^e}\bigl(\Omega^r_{n+r}(A),A\bigr)
    \longrightarrow
    \Hom_{A_f^e}\bigl(\oC_n(A_f),A\bigr).
\end{equation}
Combining \eqref{eq: adjunction isomorphism} with the isomorphisms
\(\Theta^r\) of Corollary \ref{c: iterated tensor description}, we obtain an isomorphism of
cochain complexes
\[\zeta^*\colon \Hom_{A^e}\bigl(\Tot_*(\mTA{}{}),A\bigr)
\to\overline C_\K^*(A_f,A), \]
described as follows. 
Let \(\psi=(\psi_0,\ldots,\psi_n)\in \Hom_{A^e}\bigl(\Tot_n(\mTA{}{}),A\bigr)\),
with \(\psi_r\in\Hom_{A^e}(\mTA{r}{n+r},A)\), let
\[
\mathbf x=1\otimes\mathbf a_0\otimes b_1t\otimes\mathbf a_1\otimes\cdots\otimes b_rt\otimes\mathbf a_r\otimes1\in\Omega^r_{n+r}(A),
\]
with $\mathbf a_i\in\oA^{\otimes n_i}$ and $n_0+\cdots+n_r=n-r$, and set
\begin{equation}\label{eq: y from x}
    \mathbf y
    :=(1\otimes\mathbf a_0\otimes1)
    \otimes_A(b_1\otimes\mathbf a_1\otimes1)
    \otimes_A\cdots\otimes_A
    (b_r\otimes\mathbf a_r\otimes1)
    \in\mTA{r}{n+r}.
\end{equation}
Then
\begin{equation}\label{eq: zeta}
    \zeta^n(\psi)(\mathbf x)
    =(-1)^{\omega(\mathbf x)}\psi_r(\mathbf y),
    \qquad
    \bigl((\zeta^n)^{-1}(g)\bigr)_r(\mathbf y)
    =(-1)^{\omega(\mathbf x)}g(\mathbf x),
\end{equation}
where \(\omega\) is as in \eqref{eq: Theta},  and $g \in \overline C_\K^n(A_f,A)$.

We now transport the connecting morphism through \(\zeta^*\), that is, we set
\(
    \tilde{e}
    := \zeta^{-1}\circ\overline{e}\circ\zeta.
\)
By \eqref{eq: connecting cochain map}, $\overline e(g)(\mathbf x)$ is computed by evaluating $g$ at a shortening of $\mathbf x$: we delete the first entry of $\mathbf a_0$ (if $n_0>0$) or the first entry $b_1t$ (if $n_0=0$), and the last entry of $\mathbf a_r$ (if $n_r>0$) or the last entry $b_rt$ (if $n_r=0$). 
If $x$ has degree $n+1$ and $r'$ entries in $J$, these shortenings change $\omega(x)$
by $0$, $-(n+1)$, $-r'$ and $-r'$, respectively (below, $r'=r$ for $\eta$ and
$r'=r+1$ for $\xi$).
Hence, for \(\psi \in \Hom_{A^e}(\mTA{r}{p},A)\), the cochain \(\tilde e(\psi)\) has a component \(\eta(\psi)\in \Hom_{A^e}(\mTA{r}{p+1},A)\) and a component \(\xi(\psi)\in\Hom_{A^e}(\mTA{r+1}{p+2},A)\), and we split them further as
\(\eta=\eta_{\mathrm L}+\eta_{\mathrm R}\) and \(\xi=\xi_{\mathrm L}+\xi_{\mathrm R}\), as follows.
For \(\mathbf y\in\mTA{ r}{ p+1}\) as in \eqref{eq: y from x}, let \(\mathbf y_{\mathrm L}\) (resp.\ \(\mathbf y_{\mathrm R}\)) be the tensor obtained by deleting the first entry $a_{0,1}$ of \(\mathbf a_0\) when $n_0>0$ (resp.\ the last entry $a_{r,n_r}$ of \(\mathbf a_r\) when $n_r>0$); then
\begin{equation}\label{eq: eta endpoint components}
    (\eta_{\mathrm L}\psi)(\mathbf y)=f\bigl(a_{0,1}\otimes \psi(\mathbf y_{\mathrm L})\bigr),
    \qquad
    (\eta_{\mathrm R}\psi)(\mathbf y)=(-1)^{p+1}f\bigl(\psi(\mathbf y_{\mathrm R})\otimes a_{r,n_r}\bigr),
\end{equation}
where $(\eta_{\mathrm L}\psi)(\mathbf y)=0$ if $n_0=0$, and $(\eta_{\mathrm R}\psi)(\mathbf y)=0$ if $n_r=0$.
For \(\mathbf y\in\mTA{r+1}{p+2}\) as in \eqref{eq: y from x}, let \(\mathbf y_{\mathrm L}\) (resp.\ \(\mathbf y_{\mathrm R}\)) be the tensor obtained by deleting the first factor and replacing $b_1$ by $1$ when $n_0=0$ (resp.\ the last factor when $n_{r+1}=0$); then
\begin{equation}\label{eq: xi endpoint components}
    (\xi_{\mathrm L}\psi)(\mathbf y)=(-1)^{p-r+1}b_1\psi(\mathbf y_{\mathrm L}),
    \qquad
    (\xi_{\mathrm R}\psi)(\mathbf y)=(-1)^{p}\psi(\mathbf y_{\mathrm R})b_{r+1},
\end{equation}
where $(\xi_{\mathrm L}\psi)(\mathbf y)=0$ if $n_0>0$, and $(\xi_{\mathrm R}\psi)(\mathbf y)=0$ if $n_{r+1}>0$.

\subsection{The connecting morphism on the small complex}
Dualizing the SDR \eqref{eq: original perturbation}, the connecting morphism is induced on  \(\mathcal K(A)\) by
\[
    \mathfrak e
    :=
    \bigl(\dot\beta+\dot\beta\,\dot\nabla\,\dot{\mathfrak h}\bigr)
    \,\tilde e\,
    \bigl(\dot\alpha+\dot{\mathfrak h}\,\dot\nabla\,\dot\alpha\bigr)
    =\sum_{i,j\geq0}\dot\beta(\dot\nu\dot{\mathfrak h})^j
    \,\tilde e\,(\dot{\mathfrak h}\dot\nu)^i\dot\alpha.
\]
Let \(g\in\overline C^{\,m}_\K(A)\) be a cochain in the row $r$ of $\mathcal K(A)$, and put $p=m+2r$.

For a generator \(\mathbf x\) of $\Tot(\mCA{}{})$  as an $A$-bimodule, the summand of $\mathfrak e(g)(\mathbf x)$ indexed by $(i,j)$ is
\(
    \tilde e\bigl(g\circ\alpha\circ(\nu\mathfrak h)^i\bigr)
    \bigl((\mathfrak h\nu)^j\beta(\mathbf x)\bigr).
\)
By \eqref{eq: tilde beta} and Lemma~\ref{l: basic computation of h nu}, $(\mathfrak h\nu)^j\beta(\mathbf x)$ is a linear combination of normalized tensors, and, by \eqref{eq: eta endpoint components} and \eqref{eq: xi endpoint components}, the value of $\tilde e(\psi)$ at a normalized tensor depends only on the values of $\psi$ at normalized tensors. Since $\mathfrak h$ vanishes on normalized tensors (Lemma \ref{l: computational tools}), the summands with $i>0$ vanish, and
\begin{equation}\label{eq: e reduced}
\mathfrak e(g)(\mathbf x)=\sum_{j\geq0}\tilde e(g\circ\alpha)\bigl((\mathfrak h\nu)^j\beta(\mathbf x)\bigr).
\end{equation}
In order to compute it, we first observe which normalized tensors are seen by $\tilde e(g\circ\alpha)$. For $\mathbf a\in\oA^{\otimes m}$, put $\mathbf y_{\mathbf a}:=\mathfrak u^{\otimes_A r}\otimes_A(1\otimes\mathbf a\otimes1)\in\mTA{r}{p}$. By \eqref{eq: tilde alpha}, $g\circ\alpha$ vanishes on the normalized tensors of $\mTA{r}{*}$ having a nonempty leading block, and $g\circ\alpha(\mathbf y_{\mathbf a})=g(\mathbf a)$. Hence, by \eqref{eq: eta endpoint components} and \eqref{eq: xi endpoint components}, each of the components $\eta_{\mathrm L},\eta_{\mathrm R},\xi_{\mathrm L},\xi_{\mathrm R}$ of $\tilde e(g\circ\alpha)$ vanishes on every normalized tensor $\mathbf y$, except in the corresponding case below, where $c\in\oA$:
\begin{enumerate}[(a)]
\item $\mathbf y$ is obtained from $\mathbf y_{\mathbf a}$ by adding an entry $c$ at the beginning, and $\eta_{\mathrm L}(g\circ\alpha)(\mathbf y)=f\bigl(c\otimes g(\mathbf a)\bigr)$;
\item $\mathbf y$ is obtained from $\mathbf y_{\mathbf a}$ by adding an entry $c$ at the end, and $\eta_{\mathrm R}(g\circ\alpha)(\mathbf y)=(-1)^{p+1}f\bigl(g(\mathbf a)\otimes c\bigr)$;
\item $\mathbf y=\mathfrak u\otimes_A\mathbf y_{\mathbf a}$, and $\xi_{\mathrm L}(g\circ\alpha)(\mathbf y)=(-1)^{p-r+1}g(\mathbf a)$;
\item $\mathbf y=\mathbf y_{\mathbf a}\otimes_A\mathfrak u$, and $\xi_{\mathrm R}(g\circ\alpha)(\mathbf y)=(-1)^{p}g(\mathbf a)$.
\end{enumerate}
For instance, in (a), $\mathbf y=(1\otimes c\otimes1)\otimes_A\mathfrak u^{\otimes_A(r-1)}\otimes_A(1\otimes\mathbf a\otimes1)$ if $r\geq1$, and $\mathbf y=1\otimes c\otimes\mathbf a\otimes1$ if $r=0$.

 On the other hand, by \eqref{eq: basic computation of h nu}, if $\mathbf z$ is a normalized tensor whose first nonempty block is $\mathbf a_k$, then every summand of $\mathfrak h\nu(\mathbf z)$ is of the form
\begin{equation}\label{eq: shape h nu}
\pm\beta^k(1\otimes\mathbf W\otimes1)\otimes_A(1\otimes\mathbf R\otimes1)\otimes_A(1\otimes\mathbf a_{k+1}\otimes1)\otimes_A\cdots \otimes_A(1\otimes\mathbf a_r\otimes1),
\end{equation}
where $\mathbf W=\mathbf a_k^{[1:q-1]}\otimes f(a_{k,q}\otimes a_{k,q+1})\otimes\mathbf a_k^{[q+2:q+\ell+1]}$ and $\mathbf R=\mathbf a_k^{[q+\ell+2:n_k]}$ for some $q$ and $\ell$; in particular, $\mathbf W$ is nonempty. Since the entries of $\mathbf W$ lie in the first $k+1$ factors, every summand of $(\mathfrak h\nu)^j(\mathbf z)$, $j\geq1$, has a nonempty  leading block.

\begin{proposition}\label{p: connecting morphism formulas}
Let \(r,m\geq0\), put \(p:=m+2r\), and let \(g\in\overline C^{\,m}_\K(A)\) be a cochain in the row $r$ of $\mathcal K(A)$. Then
\[
\mathfrak e(g)=\mathfrak e_0(g)+\mathfrak e_+(g)+\sum_{j=1}^r\mathfrak e_{-j}(g),
\]
where \(\mathfrak e_0(g)\), \(\mathfrak e_{+}(g)\) and \(\mathfrak e_{-j}(g)\) lie in the rows $r$, $r+1$ and $r-j$, respectively, and
    \[
    \begin{aligned}
        \mathfrak{e}_0(g)
        &={} -[g,f],\qquad
        \mathfrak{e}_+(g) ={}
        \begin{cases}
            2(-1)^m g, & r \text{ odd},\\
            0,        & r \text{ even},
        \end{cases}\\
        \mathfrak{e}_{-j}(g)
        &={}c_{p+1-j,-(r-j)}^{(j-1)}
            f(f^{\langle j\rangle}\otimes g),
        \qquad 1\leq j\leq r,
    \end{aligned}
    \]
    where $f^{\langle j\rangle}$ is as in \eqref{eq: f s}, $f(f^{\langle j\rangle}\otimes g)$ is the cochain $\mathbf a\otimes\mathbf b\mapsto f\bigl(f^{\langle j\rangle}(\mathbf a)\otimes g(\mathbf b)\bigr)$, with $\mathbf a\in\oA^{\otimes (j+1)}$ and $\mathbf b\in\oA^{\otimes m}$, as before Theorem \ref{t: CR deformation}, and, by \eqref{eq: coefficients of Gamma s},
    \[
        c_{p+1-j,-(r-j)}^{(j-1)}
        =\begin{cases}
            \displaystyle\binom{\lfloor r/2\rfloor}{j/2},
                &j\text{ even},\\[7pt]
            (-1)^m\displaystyle\binom{(r-1)/2}{(j-1)/2},
                &j\text{ odd and }r\text{ odd},\\[7pt]
            0,&j\text{ odd and }r\text{ even}.
        \end{cases}
    \]
\end{proposition}

\begin{proof}
We compute \eqref{eq: e reduced} by means of (a)--(d). If $\mathbf x$ lies in the row $r'$, then $(\mathfrak h\nu)^j\beta(\mathbf x)$ lies in the row $r'+j$. Since the tensors in (a) and (b) lie in the row $r$ and those in (c) and (d) lie in the row $r+1$, the summand $j$ of \eqref{eq: e reduced} contributes to the row $r-j$ through (a) and (b), and to the row $r+1-j$ through (c) and (d). Moreover, by \eqref{eq: shape h nu}, for $j\geq1$ every summand of $(\mathfrak h\nu)^j\beta(\mathbf x)$ has a nonempty leading block, while the tensors in (b) and (c) have no nonempty  leading block; hence (b) and (c) only contribute for $j=0$. Finally, $\beta(\mathbf x)$ is the sum of all the normalized tensors obtained by cutting $\mathbf x$ into blocks, so each of the tensors in (a)--(d) appears exactly once in it.

\emph{The component $\mathfrak e_+(g)$.} Only the summand $j=0$ contributes, through (c) and (d). For $\mathbf x\in\mCA{r+1}{p+2}$ we get $\bigl((-1)^{m+r+1}+(-1)^m\bigr)g(\mathbf x)$, which is $\mathfrak e_+(g)(\mathbf x)$.

\emph{The component $\mathfrak e_0(g)$. Let $\mathbf x=1\otimes a_1\otimes\cdots\otimes a_{m+1}\otimes1\in\mCA{r}{p+1}$. The summand $j=0$ contributes through (a) and (b):}
\begin{multline*}
f\bigl(a_1\otimes g(a_2\otimes\cdots\otimes a_{m+1})\bigr)+(-1)^{m+1}f\bigl(g(a_1\otimes\cdots\otimes a_m)\otimes a_{m+1}\bigr)\\=(-1)^{m+1}(f\circ g)(a_1\otimes\cdots\otimes a_{m+1}),
\end{multline*}
by \eqref{semicorchete}. The summands $j\geq1$ can only contribute through (d). Let $\mathbf z$ be a summand of $(\mathfrak h\nu)^{j-1}\beta(\mathbf x)$ with first nonempty block $\mathbf a_k$. A summand \eqref{eq: shape h nu} of $\mathfrak h\nu(\mathbf z)$ is of the form (d) only if its unique nonempty block is the penultimate one. Since $\mathbf W$ lies in the first $k+1$ factors, this forces the factor $1\otimes\mathbf R\otimes1$ to be the last one, that is, $\mathbf a_k$ is the last block of $\mathbf z$ and $\mathbf R$ is empty. If $j\geq2$, this is impossible, because $\mathbf z$ has a nonempty leading block. If $j=1$, then $\mathbf z=\mathfrak u^{\otimes_A r}\otimes_A\mathbf x$, and, by \eqref{eq: basic computation of h nu} with $k=r$ and $\ell=m-q$, the summands of the form (d) in $\mathfrak h\nu(\mathbf z)$ are
\[
(-1)^{p}\sum_{q=1}^{m}(-1)^{q}\,
\mathfrak u^{\otimes_A r}\otimes_A\bigl(1\otimes a_1\otimes\cdots\otimes a_{q-1}\otimes f(a_q\otimes a_{q+1})\otimes a_{q+2}\otimes\cdots\otimes a_{m+1}\otimes1\bigr)\otimes_A\mathfrak u.
\]
By (d) and \eqref{semicorchete}, they contribute $\sum_{q=1}^m(-1)^q g(a_1\otimes\cdots\otimes f(a_q\otimes a_{q+1})\otimes\cdots\otimes a_{m+1})=-(g\circ f)(\mathbf x)$. Since $(-1)^{m+1}f\circ g-g\circ f=-[g,f]$ by \eqref{corchete}, we get $\mathfrak e_0(g)=-[g,f]$.

\emph{The components $\mathfrak e_{-j}(g)$, $1\leq j\leq r$.} Only (a) contributes. Consider the map
\(
\tau_g\colon A\otimes\oA^{\otimes m}\otimes A\to A$, $b\otimes\mathbf a\otimes c\mapsto f\bigl(b\otimes g(\mathbf a)\bigr)c.
\)
We claim that, for every normalized tensor $\mathbf z\in\mTA{r-1}{p}$,
\begin{equation}\label{eq: tau g}
    \eta_{\mathrm L}(g\circ\alpha)\bigl(\mathfrak h\nu(\mathbf z)\bigr)
    =\tau_g\bigl(\alpha\nu(\mathbf z)\bigr).
\end{equation}
Let $\mathbf a_k$ be the first nonempty block of $\mathbf z$. By (a), a summand \eqref{eq: shape h nu} of $\mathfrak h\nu(\mathbf z)$ contributes to the left-hand side only if $\mathbf W$ has length one, that is, $\mathbf W=f(a_{k,1}\otimes a_{k,2})$ (so $q=1$ and $\ell=0$), if this entry lies in the first factor of $\beta^k(1\otimes\mathbf W\otimes1)$, and if all the blocks after it are empty, except the last one, which we call $\mathbf a$. By \eqref{eq: basic computation of h nu}, such a summand contributes $(-1)^{p-r+k+1}f\bigl( f(a_{k,1}\otimes a_{k,2})\otimes g(\mathbf a)\bigr)$. On the other hand, by \eqref{eq: vertical differential on T}, \eqref{eq: mathcal Fm} and \eqref{eq: tilde alpha}, the only summand of $\nu(\mathbf z)$ not killed by $\alpha$ is the one in which $\mathcal F$ acts on $\mathbf a_k$ producing $f(a_{k,1}\otimes a_{k,2})$, under the same conditions on the remaining blocks; its sign is $(-1)^{p-r+1+k}$, and $\alpha$ maps it to $f(a_{k,1}\otimes a_{k,2})\otimes\mathbf a\otimes1$. This proves \eqref{eq: tau g}.
Since $(\mathfrak h\nu)^{j-1}\beta(\mathbf x)$ is a linear combination of normalized tensors, \eqref{eq: tau g} and Proposition \ref{p: explicit computation of Gamma s} give, for $\mathbf x\in\mCA{r-j}{p+1-j}$,
\[
\begin{aligned}
\eta_{\mathrm L}(g\circ\alpha)\bigl((\mathfrak h\nu)^j\beta(\mathbf x)\bigr)
&=\tau_g\bigl(\alpha\nu(\mathfrak h\nu)^{j-1}\beta(\mathbf x)\bigr)
=\tau_g\bigl(\Gamma^{(j-1)}_{p+1-j,-(r-j)}(\mathbf x)\bigr)\\
&=c^{(j-1)}_{p+1-j,-(r-j)}f(f^{\langle j\rangle}\otimes g)(\mathbf x).
\end{aligned}
\]
The value of the coefficient follows from \eqref{eq: coefficients of Gamma s}, with $p+1-j$, $r-j$ and $j-1$ in place of $p$, $r$ and $s$; note that $(p+1-j)-(r-j)=m+r+1$.
\end{proof}

\subsection{The Hochschild cohomology \texorpdfstring{$\HH^*_\K(A_f)$}{HH(Af)}}
By Proposition \ref{p: connecting morphism formulas}, the connecting morphism is induced by the map $\mathfrak e\colon\mathcal K^n(A)\to\mathcal K^{n+1}(A)$, which anticommutes with $\delta$, since it is obtained from $\overline e$ by composing with morphisms of complexes. Putting together the small complexes computing $\HH^*_\K(A_f,J)$ and $\HH^*_\K(A_f,A)$ with this connecting morphism, we obtain a small complex computing $\HH^*_\K(A_f)$.

\begin{theorem}\label{t: CIA}
    Let \(A\) be an algebra over a field \(\K\), and
    let \(f\) be a (normalized) Hochschild \(2\)-cocycle defining the
    infinitesimal deformation \(A_f\). The cochain complex
    \((\mathcal L(A),\mathfrak d_f)\), given by
    \[
        \mathcal L (A)
        :=\mathcal K(A)\oplus\mathcal K(A),
        \qquad
        \mathfrak d_f
        :=
        \begin{pmatrix}
            \dot d+\dot\Gamma & 0\\
            \mathfrak e & \dot d+\dot\Gamma
        \end{pmatrix},
    \]
    is quasi-isomorphic to the (normalized) Hochschild cochain complex
    of \(A_f\) over \(\K\).
    For the row \(r\) in cochain degree \(m\),
    the differential is
    \[
        \begin{aligned}
            \left.\mathfrak d_f\right|_{r,m}
            ={}&
            \underbrace{
                \begin{pmatrix}
                    \dot d & 0\\
                    -[-,f] & \dot d
                \end{pmatrix}
            }_{\text{row }r}
            +(-1)^m\bigl(1-(-1)^r\bigr)
            \underbrace{
                \begin{pmatrix}
                    0 & 0\\
                    \id & 0
                \end{pmatrix}
            }_{\text{row }r+1}\\[6pt]
            &+\sum_{j=1}^{r}
            (-1)^{mj}
            \left.\genfrac{[}{]}{0pt}{}{r}{j}_q\right|_{q=-1}
            \underbrace{
                \begin{pmatrix}
                    f^{\langle j\rangle}\cup- & 0\\
                    f\bigl(f^{\langle j\rangle}\otimes-\bigr)
                        & f^{\langle j\rangle}\cup-
                \end{pmatrix}
            }_{\text{row }r-j},
        \end{aligned}
    \]
    where \(\genfrac{[}{]}{0pt}{}{r}{j}_q\) denotes the \(q\)-binomial
    coefficient, also called the Gaussian polynomial.
\end{theorem}

\begin{proof} 
    The short exact sequence of normalized Hochschild cochain complexes
    induced by \(0\to J \to A_f\to A\to0\) gives a distinguished triangle
    in the derived category of \(\K\)-vector spaces.
By the chain homotopy equivalences between $\overline C^*_\K(A_f,A)$, $\overline C^*_\K(A_f,J)$ (via $J\cong A$)
    and \(\mathcal K(A)\),
    the connecting morphism is represented by the cochain map
    \(
        \mathfrak e\colon
        \mathcal K(A)\longrightarrow\mathcal K(A)[1].
    \)
    Then the cochain complex of \(A_f\) is quasi-isomorphic to
    \(\operatorname{Cone}(\mathfrak e[-1])\).
    The row components of \(\mathfrak d_f\) follow from
    \eqref{eq: dual Gamma} and
    Proposition~\ref{p: connecting morphism formulas}.
    For a cochain \(g\) of degree \(m\) in row \(r\), the terms
    \(f(f^{\langle j\rangle}\otimes g)\) and \(f^{\langle j\rangle}\cup g\)
    both lie in row \(r-j\) and have the same coefficient 
    \[
        c^{(j-1)}_{m+2r+1-j,-(r-j)}
        =(-1)^{mj}
          \left.\genfrac{[}{]}{0pt}{}{r}{j}_q\right|_{q=-1}.
    \]
    This equality follows by comparing \eqref{eq: coefficients of Gamma s}
    with the evaluations at \(q=-1\) in
    \cite[Proposition~4.2(ii) and (iv)]{RSW04}.
\end{proof}

\begin{corollary}\label{HH sobre k}
For every $n\geq0$,
\begin{multline*}
\HH^n_\K(A_f)\cong\Coker\bigl(\mathfrak e\colon H^{n-1}(\mathcal K(A))\to H^{n}(\mathcal K(A))\bigr)\\\oplus\Ker\bigl(\mathfrak e\colon H^{n}(\mathcal K(A))\to H^{n+1}(\mathcal K(A))\bigr).
\end{multline*}
\end{corollary}

\begin{proof}
Since $\K$ is a field, this follows from Theorem \ref{t: CIA} and the long exact sequence in cohomology associated with the cone of $\mathfrak e$.
\end{proof}

Assume now that $f\circ f=0$, and write $\Gamma^m=\Gamma^m_A$. 
Then $f^{\langle j\rangle}=0$ for $j\geq2$, and, by Proposition \ref{p: connecting morphism formulas}, $\mathfrak e$ has only three components:
 $-[g,f]$ on each row, $2(-1)^mg$ from the row $2k+1$ to the row $2k+2$, and $(-1)^m f(f\otimes g)$ from the row $2k+1$ to the row $2k$. Thus $\mathfrak e$ maps $\mathcal K_k(A)$ into $\mathcal K_k(A)\oplus\mathcal K_{k+1}(A)$.
Since $[f,f]=2f\circ f=0$, the map $[-,f]$ commutes with $f\cup-$ on cohomology, so it induces maps
\[
\Upsilon\colon\Ker\Gamma^{m}\to\Ker\Gamma^{m+1},
\qquad
\overline\Upsilon\colon\Coker\Gamma^{m}\to\Coker\Gamma^{m+1}.
\]
Using the short exact sequences of Theorem \ref{HH sobre k con M}, we get:

\begin{corollary}\label{c: HH sobre k f circ f}
Assume that $f\circ f=0$, and fix splittings  $H^m(\mathcal K_0(A))\cong\mathcal D^m(A)$ of the short exact sequences of Theorem \ref{HH sobre k con M}, so that $H^n(\mathcal K(A))\cong\bigoplus_k\mathcal D^{n-2k}(A)$, where the summand $\mathcal D^{n-2k}(A)$ comes from $\mathcal K_k(A)$. Then the only possibly nonzero components of $\mathfrak e$ are the following:
\begin{enumerate}
\item[(1)] from $\mathcal D^{m}$ (in $\mathcal K_k$) to $\mathcal D^{m+1}$ (in $\mathcal K_k$), the matrix
\[\begin{pmatrix}\overline\Upsilon&\theta\\0&\Upsilon\end{pmatrix}\colon \Coker\Gamma^m\oplus\Ker\Gamma^{m+1}\longrightarrow\Coker\Gamma^{m+1}\oplus\Ker\Gamma^{m+2}\]
for some map $\theta\colon\Ker\Gamma^{m+1}\to\Coker\Gamma^{m+1}$;
\item[(2)] from $\mathcal D^{m}$ (in $\mathcal K_k$) to $\mathcal D^{m-1}$ (in $\mathcal K_{k+1}$), the map that vanishes on $\Coker\Gamma^m$ and is the composition
\[\Ker\Gamma^{m+1}\subseteq\HH^{m-1}_\K(A)\xrightarrow{\pm2}\HH^{m-1}_\K(A)\twoheadrightarrow\Coker\Gamma^{m-1}\]
on $\Ker\Gamma^{m+1}$.
\end{enumerate}
Assume moreover that, for every $m$, at least one of the following conditions holds:
\begin{enumerate}[(i)]
\item $\theta=0$ on $\Ker\Gamma^{m+1}$;
\item $\Ker\Gamma^{m+1}=0$ or $\Coker\Gamma^{m+1}=0$;
\item $\Upsilon\colon\Ker\Gamma^{m+1}\to\Ker\Gamma^{m+2}$ is injective;
\item $\overline\Upsilon\colon\Coker\Gamma^{m}\to\Coker\Gamma^{m+1}$ is surjective.
\end{enumerate}
Then, setting
\[
X^j:=\Ker\Gamma^{j+1}\oplus\Coker\Gamma^{j-2},
\qquad
\varepsilon^j:=\begin{pmatrix}\Upsilon&0\\\pm2&\overline\Upsilon\end{pmatrix}\colon X^j\to X^{j+1},
\]
we have
\begin{multline*}
\HH^n_\K(A_f)\cong \Ker\bigl(\overline\Upsilon\colon\Coker\Gamma^n\to\Coker\Gamma^{n+1}\bigr)\\\oplus\Coker\bigl(\overline\Upsilon\colon\Coker\Gamma^{n-1}\to\Coker\Gamma^n\bigr)\\\oplus\bigoplus_{k=0}^{\lfloor (n-1)/2\rfloor}\Bigl(\Ker\varepsilon^{n-2k}\oplus\Coker\varepsilon^{n-2k-1}\Bigr).
\end{multline*}
\end{corollary}

\begin{proof}
(2) is the component $2(-1)^m g$, which maps the row $1$ of $\mathcal K_k$ to the row $0$ of $\mathcal K_{k+1}$. (1) follows from the fact that the remaining components of $\mathfrak e$ preserve the row $0$ of each $\mathcal K_k$ and act as $-[-,f]$ on the rows. For the last statement, observe first that, in the block decomposition of $\mathfrak e$, the only nonzero entry in the row of $\Ker\Gamma^{m+2}$ (in $\mathcal K_k$) is $\Upsilon$, and the only nonzero entry in the column of $\Coker\Gamma^{m}$ (in $\mathcal K_k$) is $\overline\Upsilon$. 
Hence elementary row and column operations replace $\theta$ by
$\theta+\varphi\Upsilon+\overline\Upsilon\chi$ for arbitrary $\varphi$ and $\chi$
without changing the dimensions of the kernels and cokernels of $\mathfrak e$; since
Corollary \ref{HH sobre k} only involves the kernel and the cokernel of each map $\mathfrak e$
separately, these operations can be performed independently in each degree, and
under any of the conditions above we can achieve $\theta=0$. 
 If $\theta=0$, then $\mathfrak e$ maps $X^{j}=\Ker\Gamma^{j+1}\oplus\Coker\Gamma^{j-2}$, which sits in $\mathcal D^{j}\oplus\mathcal D^{j-2}$ (in $\mathcal K_k$ and $\mathcal K_{k+1}$, respectively), to $X^{j+1}$ by $\varepsilon^j$, and $\Coker\Gamma^n$ (in $\mathcal K_0$) to $\Coker\Gamma^{n+1}$ by $\overline\Upsilon$. Hence the map induced by $\mathfrak e$ on $H^*(\mathcal K(A))$ is the direct sum of
the maps $\varepsilon^j$ and $\overline\Upsilon$, and the formula follows from
Corollary \ref{HH sobre k}.
\end{proof}

\section{Examples}\label{s: examples}

In this section we show how the previous results can be used to compute the Hochschild cohomology of the deformed algebra in several particular cases.

\subsection{General consequences} From now on, by abuse of notation, we write $f$ for its class $[f]$ in $\HH^2_\K(A)$.
We will use the following maps, all of them induced by the cup product and the Gerstenhaber bracket of $\HH^*_\K(A)$:
\begin{align*}
    \Delta^n = (-1)^n[f,-] &\colon \HH^{n-1}_\K(A) \to \HH^n_\K(A), && n \geq 1, \\
    \Gamma^n = \Gamma^n_A = f \cup - &\colon \HH^{n-2}_\K(A) \to \HH^n_\K(A), && n \geq 2,
\end{align*}
with $\Gamma^0=\Gamma^1=0$, and, when $f\circ f=0$, the maps
\(
\Upsilon\colon \Ker \Gamma^{n} \to \Ker \Gamma^{n+1}
\)
and
\(
\overline{\Upsilon} \colon \Coker \Gamma^{n} \to \Coker \Gamma^{n+1}
\)
induced by $[-,f]$, see Section \ref{s: e}. Thus $\Upsilon$ is, up to sign, the restriction of $\Delta^{n-1}$ to $\Ker\Gamma^n\subseteq\HH^{n-2}_\K(A)$, and $\overline\Upsilon$ is the map induced by $\Delta^{n+1}$ on $\Coker\Gamma^n$. Recall also the maps $\varepsilon^j\colon X^j\to X^{j+1}$, $X^j=\Ker\Gamma^{j+1}\oplus\Coker\Gamma^{j-2}$, of Corollary \ref{c: HH sobre k f circ f}.

The following consequences of Theorems \ref{HH sobre R} and \ref{HH sobre k con M} and Corollary \ref{c: HH sobre k f circ f} will be used in the examples below.

\begin{proposition}\label{p: apply HHR}
 Let $A$ be a $\K$-algebra and let $f$ be a Hochschild $2$-cocycle.
 \begin{enumerate}
     \item If $\Delta^n=0$ for all $n \geq 1$, then
     $\HH^n_R(A_f) \cong \HH_\K^n(A) \oplus \HH_\K^n(A)$ for all $n$.
     \item If, for all odd $k$, $\Delta^k=0$ and $\Delta^{k+1}$ is an isomorphism, then
     $\HH^0_R(A_f)\cong\HH^0_\K(A) \oplus \HH^0_\K(A)$ and $\HH^n_R(A_f)\cong\HH^n_\K(A)$ for $n>0$.
 \end{enumerate}
\end{proposition}

\begin{proof}
By \eqref{eq: splitting HHR}, $\HH^n_R(A_f)\cong\Coker\Delta^n\oplus\Ker\Delta^{n+1}$. In (i) we get $\Coker\Delta^n=\Ker\Delta^{n+1}=\HH^n_\K(A)$ for all $n$. In (ii) we get $\Coker\Delta^n=\HH^n_\K(A)$ and $\Ker\Delta^{n+1}=0$ for $n$ odd, and $\Coker\Delta^n=0$ and $\Ker\Delta^{n+1}=\HH^n_\K(A)$ for $n>0$ even.
\end{proof}

\begin{theorem}\label{t: apply vanish}
 Let $A$ be a $\K$-algebra, let $f$ be a normalized Hochschild $2$-cocycle with $f \circ f=0$, and let $M$ be an $A$-bimodule.
 \begin{enumerate}
     \item If $\Gamma^n_M=0$ for all $n$, then
      \[\HH^n_\K(A_f,M) \cong \bigoplus_{m=0}^n \HH_\K^m(A,M).\]
  \item If $\Gamma^n = 0$ and $\Delta^n=0$ for all $n$, and the map $\theta$ of Corollary \ref{c: HH sobre k f circ f} vanishes, then
\[ \HH_\K^n (A_f) \cong 
    \begin{cases}
        \HH_\K^{n}(A) \oplus \bigoplus_{r=0}^{n} \HH_\K^{r}(A) & \mbox{if $\Char \K \not =2$,} \\
    \bigoplus_{r=0}^{n} \HH_\K^{r}(A) \oplus \bigoplus_{r=0}^{n} \HH_\K^{r}(A)
    & \mbox{if $\Char \K =2$.}
    \end{cases} \]
 \end{enumerate}
\end{theorem}

\begin{proof}
(i) In this case $\mathcal D^m(M)=\HH^m_\K(A,M)\oplus\HH^{m-1}_\K(A,M)$, and the result follows from Theorem \ref{HH sobre k con M}.
(ii) Now $\Upsilon=0$, $\overline\Upsilon=0$, $X^j=\HH^{j-1}_\K(A)\oplus\HH^{j-2}_\K(A)$ and $\varepsilon^j(x,y)=(0,\pm2x)$. If $\Char\K\neq2$, then $\Ker\varepsilon^j\cong\HH^{j-2}_\K(A)$ and $\Coker\varepsilon^{j-1}\cong\HH^{j-1}_\K(A)$; if $\Char\K=2$, then $\varepsilon^j=0$. The result follows from Corollary \ref{c: HH sobre k f circ f}.
\end{proof}

\begin{example}\label{ex: trivial}
If $f$ is a coboundary, then $A_f\cong A\otimes_\K R$ (see Section \ref{s: small complex}), so we may assume $f=0$. Then $\Delta=0$, $\Gamma=0$ and $\theta=0$, and Proposition \ref{p: apply HHR}(i) and Theorem \ref{t: apply vanish}(ii) give
\begin{align*}
\HH^*_R(A\otimes_\K R) & \cong \HH^*_\K(A) \otimes_\K R, \\
    \HH_\K^*(A \otimes_\K R) & \cong \HH_\K^*(A) \otimes_\K \HH_\K^*(R),
\end{align*}
in accordance with the K\"unneth formula, since $\HH^0_\K(R)=R$, and, for $n>0$, $\HH^n_\K(R)\cong\K$ if $\Char\K\neq2$ and $\HH^n_\K(R)\cong R$ if $\Char\K=2$ (see the proof of Theorem \ref{t: spectral}, and see also \cite[Section~5]{CMRS}).
\end{example}

In the remaining examples $A=\K Q/I$ is a quotient of a path algebra. Recall that any
finite-dimensional algebra over an algebraically closed field $\K$ is Morita equivalent to
such a quotient, where $Q$ is a finite quiver and $I$ is an admissible ideal of the path
algebra $\K Q$, see \cite{ARS97}. For an arrow $\alpha$ of $Q$ we denote by $s(\alpha)$ and
$t(\alpha)$ its source and target, and by $e_i$ the trivial path at the vertex $i$; paths
are composed from left to right, so that $\alpha\beta\neq0$ in $\K Q$ only if
$t(\alpha)=s(\beta)$. A presentation by quiver and relations for $A_f$, as well as a proof
of the good behavior of deformations under Morita equivalence, can be found in \cite{RRRV22}.
In these examples $A$ is graded by the length of paths, and $f$ is homogeneous.
 In this situation the following criterion may be used to check the hypothesis on $\theta$.

\begin{remark}\label{r: theta grading}
Assume that $A=\bigoplus_{w}A_w$ is a graded algebra and that $f$ is homogeneous of weight $w_f$, where a cochain $g\colon A^{\otimes m}\to A$ has weight $w$ if it maps $A_{w_1}\otimes\cdots\otimes A_{w_m}$ into $A_{w_1+\cdots+w_m+w}$. Then all the complexes and maps of Corollary \ref{c: HH sobre k f circ f} are graded, the splittings can be chosen homogeneous, and $\theta$ is homogeneous of weight $2w_f$, since it is induced by $(-1)^m f(f\otimes-)$ and by $[-,f]$ applied to a cochain $u$ with ${\dot d}u=\pm f\cup x$. Hence $\theta=0$ whenever, for every $m$, no weight of $\Coker\Gamma^{m+1}$ is equal to $2w_f$ plus a weight of $\Ker\Gamma^{m+1}$.
\end{remark}

\begin{remark}\label{e: bounded quiver algebras}
    Let \(A=\K Q/I\) be a finite-dimensional algebra, and let
    \(E=\bigoplus_{i\in Q_0}\K e_i\) be the subalgebra spanned by the trivial paths. The quotient \(A/\K 1_A\to A/E\) and balancing over \(E\)
    give a chain map from the normalized Hochschild resolution of \(A\) to
    the normalized \(E\)-relative bar resolution, whose term in degree
    \(m\) is \(A\otimes_E(A/E)^{\otimes_E m}\otimes_E A\).
    Since \(E\) is separable over \(\K\), both complexes are projective
    \(A^e\)-resolutions of \(A\). The quotient map lifts \(\id_A\), so it
    is a chain homotopy equivalence. Applying \(\Hom_{A^e}(-,A)\) gives
    the inclusion
    \[
        \iota\colon \overline{C}_E^*(A,A)
        \lhook\joinrel\longrightarrow \overline C_\K^*(A,A),
        \qquad
        \overline{C}_E^m(A,A):=\Hom_{E^e}\bigl((A/E)^{\otimes_E m},A\bigr),
    \]
    which is a quasi-isomorphism. In particular, every Hochschild
    \(2\)-cocycle is cohomologous to a normalized \(E\)-relative
    \(2\)-cocycle. Replacing \(f\) by such a representative yields an
    isomorphic infinitesimal deformation, so we may assume that
    \(f\in \overline{C}_E^2(A,A)\).
The Hochschild differential, cup products, and insertions preserve
    normalized \(E\)-relative cochains. The maps
    \(g\mapsto f(f^{\langle j\rangle}\otimes g)\) also preserve them.
    Thus \(\delta\) and \(\mathfrak e\) restrict to
    \(\mathcal K_E(A)\), where
    \[
        \mathcal K_E^n(A):=\bigoplus_{r=0}^n \overline{C}_E^{\,n-r}(A,A).
    \]
    The rowwise inclusions induce a morphism of cochain complexes
    \(\widehat\iota\colon\mathcal K_E(A)\to
    \mathcal K(A)\) that commutes with \(\mathfrak e\).
    Finally, the spectral sequences associated with the row filtrations
    of the two complexes show that \(\widehat\iota\) is a
    quasi-isomorphism. Consequently, the complex formed by two copies
    of \(\mathcal K_E(A)\) with the differential
    \(\mathfrak d_f\) of Theorem~\ref{t: CIA} computes \(\HH_\K^*(A_f)\).
    We have implemented this construction in Python to compute the
    dimensions of the Hochschild cohomology groups of \(A_f\).
    The source code is freely available at
    \url{https://github.com/emmanueljerez/hh-infinitesimal-deformations}.
\end{remark}

\subsection{An oriented cycle}

\begin{example} \label{ex: cycle}
Let $A=\K Q/I$, where $Q$ is the oriented cycle of length $l$
\[ \xymatrix{ \scriptscriptstyle2  \ar@/^/[r]^{\alpha_2} & \scriptscriptstyle3  \ar@{.}@/^/[d] &  \\ \scriptscriptstyle1   \ar@/^/[u]^{\alpha_1}  & \scriptscriptstyle l  \ar@/^/[l] ^{\alpha_l} 
   }\]
   and $I$ is generated by $ \alpha_{1}\alpha_{2}\cdots\alpha_l\alpha_{1}$. By \cite[Example 6.1]{RR18a}, $\HH_\K^0(A)= \K f_0 \oplus \K f_0'$, with $f_0=1$, $f'_0=\sum_{i=1}^{l}\alpha_i\alpha_{i+1}\cdots\alpha_{i-1}$, the sum of all the cycles of length $l$, and $\HH_\K^n(A)= \K f_n$ for $n \geq 1$, where $f:=f_2$ is the normalized Hochschild $2$-cocycle defined on paths by
			\[f(a \otimes b) = \begin{cases}
				a'\alpha_1 b', &\mbox{if $ab=a'\alpha_1\alpha_2 \cdots \alpha_l\alpha_1 b' $ in $\K Q$}, \\
				0, &\mbox{otherwise.}
			\end{cases} \]
One checks directly that $f\circ f=0$. The infinitesimal deformation $A_f$ is presented by the quiver $Q_f$
  \[\xymatrix{ \scriptscriptstyle2 \ar@(dl,ul)^{\gamma_2} \ar@/^/[r]^{\alpha_2} & \scriptscriptstyle3 \ar@(ur,dr)^{\gamma_3} \ar@{.}@/^/[d] &  \\ \scriptscriptstyle1  \ar@(dl,ul)_{\gamma_1} \ar@/^/[u]^{\alpha_1}  & \scriptscriptstyle l \ar@(ur,dr)^{\gamma_l} \ar@/^/[l] ^{\alpha_l} 
   }\]
and the ideal
\[
    \begin{aligned}
    I_f =  \langle\, &\gamma_1\alpha_1 - \alpha_1\gamma_{2},\ \gamma_2\alpha_2 - \alpha_2\gamma_3,\ \ldots,\ \gamma_l\alpha_l - \alpha_l\gamma_{1},\\
    &\gamma_1^2,\ \ldots,\ \gamma_l^2,\ \alpha_{1}\alpha_{2}\cdots  \alpha_l\alpha_{1} - \alpha_1\gamma_2 \,\rangle,
    \end{aligned}
\]
where $\gamma_i$ corresponds to $e_it$.
The Gerstenhaber structure of $\HH^*_\K(A)$ in positive degrees has been described in \cite[Example 6.1]{RR18a}, and the products involving $\HH^0_\K(A)$ follow directly from the definitions:
\begin{align*}
     f \cup f_0 & = f, \qquad f \cup f_0' = 0, \qquad f \cup f_n = 0 \quad (n\geq1),\\
    [f, f_0] & = [f, f'_0] = 0, \qquad [f, f_n] = f_{n+1} \quad (n \text{ odd}),\qquad [f, f_n] = 0\quad (n>0 \text{ even}).
\end{align*}

\emph{The cohomology $\HH^*_R(A_f)$.} For every odd $k$, $\Delta^k=0$ and $\Delta^{k+1}$ is an isomorphism, so, by Proposition \ref{p: apply HHR}(ii),
\[\HH^0_R(A_f)\cong\HH^0_\K(A) \oplus \HH^0_\K(A),\qquad \HH^n_R(A_f)\cong \HH^n_\K(A)\quad(n>0).\]

\emph{The cohomology $\HH^*_\K(A_f, A)$.} The map $\Gamma^2$ has rank one, with $\Ker\Gamma^2=\K f_0'$ and $\Coker\Gamma^2=0$, while $\Gamma^n=0$ for $n\geq3$. Hence $\mathcal D^0=\HH^0_\K(A)$, $\mathcal D^1=\HH^1_\K(A)\oplus\K f_0'$, $\mathcal D^2=\HH^1_\K(A)$ and $\mathcal D^m=\HH^m_\K(A)\oplus\HH^{m-1}_\K(A)$ for $m\geq3$, and Theorem \ref{HH sobre k con M} gives
\[
\dim\HH^n_\K(A_f,A)=\begin{cases}2,&n=0,1,\\ n+1,&n\geq2.\end{cases}
\]

\emph{The cohomology $\HH^*_\K(A_f)$.} We have $X^1=\K f_0'$, $X^2=\HH^1_\K(A)\oplus\HH^0_\K(A)$, $X^3=\HH^2_\K(A)\oplus\HH^1_\K(A)$, $X^4=\HH^3_\K(A)$ and $X^j=\HH^{j-1}_\K(A)\oplus\HH^{j-2}_\K(A)$ for $j\geq5$. The map $\Upsilon$ is nonzero exactly on $\HH^n_\K(A)$ for $n$ odd, and $\overline\Upsilon\colon\Coker\Gamma^n\to\Coker\Gamma^{n+1}$ is nonzero exactly for $n\geq3$ odd. For each $m\geq2$, either $\Upsilon\colon\Ker\Gamma^{m+1}\to\Ker\Gamma^{m+2}$ is an isomorphism ($m$ even) or $\overline\Upsilon\colon\Coker\Gamma^{m}\to\Coker\Gamma^{m+1}$ is an isomorphism ($m$ odd), while $\Ker\Gamma^1=0$ and $\Coker\Gamma^2=0$, so one of the conditions (ii)–(iv) of Corollary \ref{c: HH sobre k f circ f} holds for every $m$. Note that here the hypothesis on $\theta$ does not follow from Remark \ref{r: theta grading}.
Therefore $\operatorname{rk}\varepsilon^2=\operatorname{rk}\varepsilon^j=1$ for $j\geq4$, $\varepsilon^3=0$, and $\operatorname{rk}\varepsilon^1$ is $1$ if $\Char\K\neq2$ and $0$ if $\Char\K=2$. We obtain $\dim\HH^0_\K(A_f)=4$ and, for $n\geq1$,
\[
\dim\HH^n_\K(A_f)=\begin{cases} n+2, & \Char\K\neq2,\\ n+3, & \Char\K=2.\end{cases}
\]
\end{example}

\subsection{Gentle algebras}
Recall that $A = \K Q/I$ is a gentle algebra if the following conditions hold: 
\begin{enumerate}
    \item The quiver $Q$ is finite;
    \item There are at most two incoming and at most two outgoing arrows at each vertex in the quiver $Q$;
    \item For each arrow $\alpha$ in $Q$ there exists at most one arrow $\beta$ such that $\alpha \beta \not \in I$ and at most one arrow $\gamma$ such that 
    $\gamma \alpha \not \in I$;
     \item For each arrow $\alpha$ in $Q$ there exists at most one arrow $\beta$ such that $t(\alpha)=s(\beta)$ and $\alpha \beta  \in I$, and at most one arrow $\gamma$ such that $s(\alpha)=t(\gamma)$ and
    $\gamma \alpha  \in I$;
    \item The ideal $I$ is generated by paths of length $2$.
\end{enumerate}
The Hochschild cohomology of gentle algebras and its Gerstenhaber structure have been studied in \cite{RR18b, CSSS}.
\begin{theorem}\label{t: gentle anula}
    Assume $\Char \K \not =2$.
	Let $A = \K Q/I$ be a gentle algebra and let $f$ be a Hochschild $2$-cocycle. Assume the following conditions:
    \begin{enumerate}
        \item[(1)]  for every loop $\alpha$, the coefficient of $e_{s(\alpha)}$ in $f(\alpha\otimes\alpha)$ is zero;
        \item[(2)] for every cycle $\alpha_1\alpha_2$ with $\alpha_1\alpha_2,\alpha_2\alpha_1\in I$, the coefficient of $e_{s(\alpha_1)}$ in $f(\alpha_1\otimes\alpha_2)$ is zero. 
    \end{enumerate}
    Then $\Gamma^n = 0$ and $\Delta^{n} = 0$ for any $n \geq 3$. In particular, $\Upsilon=0$ on $\Ker\Gamma^n$ for $n\geq4$ and $\overline\Upsilon=0$ on $\Coker\Gamma^n$ for $n\geq2$.
\end{theorem}

\begin{proof} We use the notation of \cite{RR18b},  identify $f$ and $g$ with their images under the comparison morphisms of \cite[Section~4.1]{RR18b}, and write $f=f_1+f_2$ and $g=g_1+g_2\in\HH^m_\K(A)$ as in \cite[Remark~1]{RR18b}.
By \cite[Lemma~3]{RR18b}, $f_1$ is a linear combination of empty pairs and of the norms of the pairs in $\mathcal G_2$, whose coefficients are those appearing in (1) and (2); hence $f_1\in\K\mathcal E_2$. Since $\Char\K\neq2$, the proof of \cite[Corollary~4]{RR18b} gives $\K(1,1)^{\mathcal G}_2\subseteq\operatorname{Im}F_2$, so, by \cite[Proposition~4]{RR18b}, we may assume that $f_2\in\K\bigl({}^-(0,0)^-_2\bigr)$. With these properties of $f_1$ and $f_2$, the arguments in the proofs of \cite[Propositions~5 and~6]{RR18b} give $f_1\cup g=0=f_2\cup g_2$ and, for $m\geq2$, $f_i\circ g_1=0=g_i\circ f_1$ and $g\circ f_2=0$, the latter by \cite[Lemma~5]{RR18b}. It remains to show that $f_2\cup g_1=0$ and, for $m\geq2$, that $f\circ g_2=0$. We first observe:

$(\ast)$ \emph{if $(\alpha_1\cdots\alpha_k,e_{s(\alpha_1)})\in\mathcal G_k$, the components of $f$ on the pairs $(\alpha_j\alpha_{j+1},\gamma)$ vanish} (indices modulo $k$). For $\gamma$ trivial this follows from (1) and (2). Otherwise $\gamma$ starts with an arrow $\delta\neq\alpha_j$, so $\alpha_{j-1}\delta\notin I$, since $A$ is gentle, and hence $\alpha_{j-1}\gamma\neq0$, which contradicts $(\alpha_j\alpha_{j+1},\gamma)\in{}^-(0,0)^-_2$.

By \cite[Lemma~3 and Proposition~4]{RR18b}, we may assume that $g_1$ is a linear combination of empty pairs and of norms of pairs in $\mathcal G_m$, and that $g_2$ is a linear combination of elements of ${}^-(0,0)^-_m$, for which $f\circ g_2=0$ by \cite[Lemma~5]{RR18b}, and of pairs $(\alpha_1\cdots\alpha_{m-1}\alpha_1,\alpha_1)$ with $(\alpha_1\cdots\alpha_{m-1},e_{s(\alpha_1)})\in\mathcal G_{m-1}$. Since $A$ is gentle, the formulas of \cite[Section~4.2]{RR18b} show that the remaining products only depend on the components of $f$ on pairs of consecutive arrows of the corresponding cycles, so they vanish by $(\ast)$. Hence $f\cup g=0$ for $m\geq1$ and $[f,g]=0$ for $m\geq2$, that is, $\Gamma^n=0$ and $\Delta^n=0$ for $n\geq3$.
\end{proof}

\begin{example}\label{ex: gentle}
Assume $\Char \K \not = 2$.
Let $A = \K Q/I$ be a gentle algebra, and
let $f$ be a normalized Hochschild $2$-cocycle with $f\circ f=0$ which is not a
coboundary and satisfies the conditions of Theorem \ref{t: gentle anula}.
We have $\HH^0_\K(A)=Z(A)= \K \oplus \mathfrak Z$, where
$\mathfrak Z=Z(A)\cap\rad A$, and, by the description of $\HH^0_\K(A)$ given in \cite[Theorem~1]{RR18b}, $\Delta^1=0$, $\Gamma^2(1) = f$ and $\Gamma^2(\mathfrak Z)=0$.

\emph{The cohomology $\HH^*_R(A_f)$.}  Since $\Delta^n=0$ for $n\neq2$, \eqref{eq: splitting HHR} gives
\[
\HH^n_R(A_f)\cong
\begin{cases}
\HH^n_\K(A)\oplus\HH^n_\K(A), & n=0 \text{ or } n\geq3,\\
\HH^1_\K(A)\oplus\Ker\Delta^2, & n=1,\\
\Coker\Delta^2\oplus\HH^2_\K(A), & n=2.
\end{cases}
\]

\emph{The cohomology $\HH^*_\K(A_f)$.} By Theorem \ref{t: gentle anula},
\begin{align*}
\Ker{\Gamma}^{n} & \cong \begin{cases}
   \mathfrak Z &   \mbox{if $n = 2$,}  \\
   \HH_\K^{n-2}(A) & \mbox{if $n >2 $,}\end{cases} &
\Coker\Gamma^{n} & \cong \begin{cases}
   \HH_\K^{2}(A)/\langle f\rangle & \mbox{if $n = 2$,} \\
   \HH_\K^{n}(A) &   \mbox{if $n \neq  2$,}  \end{cases}  
\end{align*}
and the only possibly nonzero maps $\Upsilon$ and $\overline\Upsilon$ are $\Upsilon=\pm\Delta^2\colon\Ker\Gamma^3=\HH^1_\K(A)\to\Ker\Gamma^4=\HH^2_\K(A)$ and the map $\overline\Upsilon\colon\Coker\Gamma^1=\HH^1_\K(A)\to\Coker\Gamma^2=\HH^2_\K(A)/\langle f\rangle$ induced by $\Delta^2$. Hence
\begin{align*}
    X^1& = \mathfrak Z, &
    X^2& = \HH_\K^{1}(A)  \oplus \HH_\K^{0}(A), \\
    X^3& = \HH_\K^{2}(A) \oplus \HH_\K^{1}(A), &
    X^4& = \HH_\K^{3}(A) \oplus \HH_\K^{2}(A)/\langle f\rangle, \\
    X^n& = \HH_\K^{n-1}(A)  \oplus \HH_\K^{n-2}(A), &&n\geq5,
\end{align*}
and
\[ \varepsilon^{1} = \begin{pmatrix}
            0  \\ 
            \pm2 
        \end{pmatrix}, \quad
        \varepsilon^{2} = \begin{pmatrix}
            \Upsilon & 0 \\ 
            \pm2 & 0
        \end{pmatrix}, \quad
        \varepsilon^{3} = \begin{pmatrix}
            0 & 0 \\ 
            \pm2 & \overline{\Upsilon}
        \end{pmatrix},
        \quad
        \varepsilon^{n} = \begin{pmatrix}
            0 & 0 \\ 
            \pm2 & 0
        \end{pmatrix}\quad (n\geq4).
   \]
Since $2$ is invertible, a direct computation gives $\Coker\varepsilon^0=\mathfrak Z$, $\Ker\varepsilon^1=0$, $\Coker\varepsilon^1\cong\HH^1_\K(A)\oplus\K$, $\Ker\varepsilon^2\cong\HH^0_\K(A)$, $\Coker\varepsilon^2\cong\HH^2_\K(A)$, $\Ker\varepsilon^3\cong\HH^1_\K(A)\oplus\K$ (whatever $\overline\Upsilon$ is), $\Coker\varepsilon^3\cong\HH^3_\K(A)$, and $\Ker\varepsilon^n\cong\Coker\Gamma^{n-2}$, $\Coker\varepsilon^n\cong\HH^n_\K(A)$ for $n\geq4$.

From now on we assume that the hypothesis on $\theta$ of Corollary \ref{c: HH sobre k f circ f} holds. By the above, it holds for $m=0$, since $\Ker\Gamma^1=0$; for $m=1$ it holds, for instance, if $\mathfrak Z=0$ or if $\overline\Upsilon\colon\HH^1_\K(A)\to\HH^2_\K(A)/\langle f\rangle$ is surjective; for $m=2$, if $\Upsilon=\pm\Delta^2$ is injective on $\HH^1_\K(A)$ or if $\HH^3_\K(A)=0$; and, for $m\geq3$, since $\Upsilon$ and $\overline\Upsilon$ vanish, it means that $\theta=0$ on $\Ker\Gamma^{m+1}=\HH^{m-1}_\K(A)$, unless $\HH^{m-1}_\K(A)=0$ or $\HH^{m+1}_\K(A)=0$. This assumption is only used in the computation of $\HH^n_\K(A_f)$ for $n\geq1$: the cohomology $\HH^*_R(A_f)$, the spaces $\Ker\Gamma^n$, $\Coker\Gamma^n$ and $X^j$, the maps $\varepsilon^j$ and $\HH^0_\K(A_f)$ do not depend on it. Under this assumption, Corollary \ref{c: HH sobre k f circ f} gives
\begin{align*}
    \HH_\K^0 (A_f) & \cong \HH^{0}_\K(A) \oplus \HH^{0}_\K(A),\\
    \HH_\K^1 (A_f) & \cong \Ker \overline{\Upsilon} \oplus \HH^1_\K(A) \oplus \mathfrak Z,  \\
    \HH_\K^2 (A_f) & \cong  \HH^{2}_\K(A) \oplus \Coker \overline{\Upsilon} \oplus \HH^1_\K(A)
     \oplus \HH^0_\K(A), \\
     \HH_\K^n (A_f) & \cong 
    \HH^{n}_\K(A) \oplus
     \bigoplus_{r=0}^{n} \HH^{r}_\K(A) \qquad (n\geq3),
\end{align*}  
where $\overline\Upsilon\colon\HH^1_\K(A)\to\HH^2_\K(A)/\langle f\rangle$ is the map above. Thus, in degrees $n\geq3$, $\HH^n_\K(A_f)$ is isomorphic to the Hochschild cohomology of the trivial deformation $A\otimes_\K R$, see Example \ref{ex: trivial}.

Assume now that $f$ is defined in terms of a fixed path $\alpha_1 \alpha_2$ in $I$ and a path $\gamma$ parallel to $\alpha_1\alpha_2$, not in $I$, as follows:
\[f(a \otimes b) =  \begin{cases}
   a' \gamma b' &   \mbox{if $ab = a'\alpha_1\alpha_2 b'$,}  \\
   0 & \mbox{ otherwise,}\end{cases}\] 
for any pair of paths $a,b$ in $Q$. In this case, the description of $\HH^1_\K(A)$ given in \cite[Theorem~1]{RR18b} and the formula for the bracket given in \cite[Section~6.1]{RR18a} imply that $[\HH^1_\K(A),f]=\langle f\rangle$. Then $\Delta^2$ has rank one and $\overline{\Upsilon} = 0$, so
\begin{align*}
    \HH_R^1  (A_f) & \cong \HH^{1}_\K(A) \oplus \Ker\Delta^2, &
    \HH_R^2  (A_f) & \cong \HH^{2}_\K(A)/\langle f\rangle \oplus \HH^{2}_\K(A),\\
    \HH_\K^1  (A_f) & \cong \HH^{1}_\K(A) \oplus \HH^{1}_\K(A) \oplus \mathfrak Z, &
     \HH_\K^2  (A_f) & \cong \HH^{2}_\K(A) \oplus  \HH^{2}_\K(A)/\langle f\rangle \\
     &&&\quad\oplus \HH^1_\K(A) \oplus \HH^0_\K(A),
\end{align*}
where $\dim\Ker\Delta^2=\dim\HH^1_\K(A)-1$.
\end{example}

The next two examples show that condition (2) and the assumption $\Char\K\neq2$ in Theorem \ref{t: gentle anula} cannot be dropped; for condition (1), see Example \ref{ex: truncated} with $m=2$.

\begin{example}\label{ex: gentle 2-cycle}
    Let $A = \K Q/I$ be the gentle algebra with $Q$ the cycle
    \[\xymatrix{ \scriptscriptstyle1 \ar@/^/[r]^{\alpha_1} &  \ar@/^/[l]^{\alpha_2} \scriptscriptstyle2
   },\]
    $I= \langle\alpha_1 \alpha_2, \alpha_2 \alpha_1\rangle$ and $f$ the $2$-cocycle given by $f(\alpha_1\otimes\alpha_2)=e_1$ and $f(\alpha_2\otimes\alpha_1)=e_2$. Then $f\circ f=0$, and the infinitesimal deformation is $A_f= \K Q/I_f$, with $I_f= \langle\alpha_1\alpha_2\alpha_1\alpha_2, \alpha_2\alpha_1\alpha_2\alpha_1\rangle$.
     From \cite[Example 7]{RR18b}, we know that $\HH_\K^n(A)= \K f_n$ for any $n \geq 0$; in particular $f = f_2$.  Using \cite[proof of Theorem 3 and Theorem 4]{RR18b}, we can describe the Gerstenhaber structure of $\HH^*_\K(A)$:
\[
     f \cup f_n = f_{n+2} \quad(n \geq 0),\qquad
     [f, f_n] = 0 \quad (n\text{ even}),\qquad
    [f, f_n] =  f_{n+1}\quad (n\text{ odd}).
\]
\emph{The cohomology $\HH^*_R(A_f)$.} For any odd $k$, $\Delta^k=0$ and $\Delta^{k+1}$ is an isomorphism, and Proposition \ref{p: apply HHR}(ii) gives
     \[\HH^0_R(A_f)\cong\HH^0_\K(A) \oplus \HH^0_\K(A),\qquad \HH^n_R(A_f)\cong \HH^n_\K(A)\quad(n>0).\]
\emph{The cohomology $\HH^*_\K(A_f)$.}
Since $\Gamma^n$ is an isomorphism for any $n\geq 2$, we have that 
$\Ker\Gamma^{n} =0$ for all $n$, $\Coker \Gamma^{n} = 0$ for $n \geq 2 $, $\Coker \Gamma^0 = \HH^0_\K(A)$ and $\Coker \Gamma^1 = \HH^1_\K(A)$; in particular $\theta=0$. Note that the conclusion of Theorem \ref{t: gentle anula} fails, since $\Gamma^n\neq0$ for all $n\geq2$ and $\Delta^n\neq0$ for all even $n\geq2$. Hence $X^2=\HH^0_\K(A)$, $X^3=\HH^1_\K(A)$, $X^j=0$ otherwise, and $\varepsilon^2=\overline{\Upsilon}\colon\HH^0_\K(A) \to \HH^1_\K(A)$ is zero. By Corollary \ref{c: HH sobre k f circ f},
\[ \HH_\K^n (A_f) \cong 
    \begin{cases}
        \HH^{0}_\K(A) \oplus
      \HH_\K^{0}(A)     & \mbox{if $n$ is even,} \\
       \HH^{1}_\K(A) \oplus
      \HH_\K^{1}(A)   & \mbox{if $n$ is odd.}
    \end{cases}
    \] 
\end{example}

\begin{example}\label{ex: char 2}
    Assume $\Char \K=2$.
    Let $A = \K Q/I$ be the gentle algebra with $Q$ the loop $\alpha$ and $f$ the $2$-cocycle given by $f(\alpha\otimes \alpha)=\alpha$. In this case $A=\K[x]/(x^2)$, $f\circ f=0$ and $A_f=\K [x,y]/ \langle x^{2} - xy, y^{2}\rangle$.
From \cite[Proposition 2.2]{H00} we get that
$\HH_\K^n(A) \cong A$ for any $n\geq 0$. Let $\{g_1^n,g_2^n \}$ be a basis of $\HH_\K^n(A)$, with $g^2_1=f$. From \cite[p. 24]{RR18b}, the Gerstenhaber structure is given by
 \begin{align*}
f \cup  g_1^{n} & = 0, & f \cup  g_2^{n}& = g_1^{n+2}, &&  \\ 
  [f, g_i^{n}] & =  g_i^{n+1}, &&&& i=1,2,\ n \text{ odd},  \\
    [f, g_i^{n}] & = 0, &&&& i=1,2,\ n \text{ even}.
\end{align*} 

\emph{The cohomology $\HH^*_R(A_f)$.}
For any odd $k$, $\Delta^k=0$ and $\Delta^{k+1}$ is an isomorphism, and Proposition \ref{p: apply HHR}(ii) gives
\[\HH^0_R(A_f) \cong  A \oplus A,\qquad \HH^n_R(A_f) \cong A\quad(n>0).\]

\emph{The cohomology $\HH^*_\K(A_f)$.} We have
   \begin{align*}
       \Coker \Gamma^0 & = \langle g^0_1, g^0_2\rangle,  & 
       \Coker \Gamma^1 & = \langle g^1_1, g^1_2\rangle, \\
       \Ker \Gamma^{n} & = \langle g^{n-2}_1\rangle,  &
      \Coker \Gamma^{n} &=  \langle g^n_2\rangle & &\mbox{if $n \geq 2$.}
   \end{align*}
Grading $A$ by the degree in $x$, $f$ has weight $-1$, and one checks that the classes in $\Ker\Gamma^{m+1}$ have weight $2-m$ while those of $\Coker\Gamma^{m+1}$ have weight $-m-1$; hence $\theta=0$ by Remark \ref{r: theta grading}.
Now $\Upsilon\colon\Ker\Gamma^n\to\Ker\Gamma^{n+1}$ is nonzero exactly when  $n\geq3$ is odd, and $\overline\Upsilon\colon\Coker\Gamma^n\to\Coker\Gamma^{n+1}$ is nonzero exactly when $n$ is odd, while all the maps $\pm2$ vanish.
Hence $\varepsilon^1=0$ and $\operatorname{rk}\varepsilon^j=1$ for $j\geq2$, and Corollary \ref{c: HH sobre k f circ f} gives
   \[\dim \HH_\K^n (A_f) = n+4.\] 
  Note that $f$ satisfies conditions (1) and (2) of Theorem \ref{t: gentle anula}, but $\Delta^n\neq0$ for every even $n$; hence the assumption $\Char\K\neq2$ in Theorem \ref{t: gentle anula} is necessary.
\end{example}

\subsection{Truncated polynomial algebras}

\begin{example}\label{ex: truncated}
Let $A=\K[x]/(x^m)$, $m \geq 2$, and let $f \in \Hom_\K(A \otimes A, A)$ be the Hochschild $2$-cocycle defined by
		\[
		f(x^i \otimes x^j) = 
		\begin{cases}
	x^{i+j-m}, & \mbox{if $i+j \geq m$}, \\
	0, & \mbox{otherwise,}
	\end{cases}
	 \] 
for $0\leq i,j<m$. Then $f\circ f=0$ and $A_f\cong\K[x]/(x^{2m})$, with $t=x^m$; see also \cite{RRRV22}.
    From \cite[Proposition 2.2]{H00} we get that
\[ \HH_\K^n(A) \cong 
\begin{cases}
    A, & \mbox{if $n=0$,} \\
    A/m x^{m-1} A & \mbox{if $n$ is even and $n>0$,} \\
    \Ann_A(mx^{m-1}) & \mbox{if $n$ is odd.}
\end{cases}\]
Assume that $\Char\K=0$, or that $\Char\K=2$ and $m$ is odd. Then $\HH^0_\K(A) \cong \K^m$ and $\HH^n_\K(A) \cong \K^{m-1}$ if $n>0$. Let $\{g_i^0\}_{1\leq i\leq m}$ and $\{g_i^n\}_{1\leq i\leq m-1}$, $n\geq1$, be bases of these spaces, with $g_i^0=x^{i-1}$ and $f=g^2_1$. From \cite[p. 24]{RR18b}, the Gerstenhaber structure of $\HH_\K^*(A)$ is given by
 \begin{align*}
 f \cup  g_m^{0} & = 0, & f \cup  g_i^{0}& = g_i^{2}, && 1 \leq i <m,\\ 
f \cup  g_i^{n} & = g_i^{n+2}, &&&& 1 \leq i \leq m-1,\ n \geq 1,\\
    [f, g_i^{n}] & = n g_i^{n+1}, &&&& 1 \leq i \leq m-1,\ n \text{ odd},  \\
    [f, g_i^{n}] & = 0, &&&& n \text{ even}.
\end{align*}

\emph{The cohomology $\HH^*_R(A_f)$.} For any odd $k$, $\Delta^k=0$ and $\Delta^{k+1}$ is an isomorphism, and Proposition \ref{p: apply HHR}(ii) gives
\[\HH^0_R(A_f)\cong \HH^0_\K(A) \oplus \HH^0_\K(A) \cong \K^{2m},\qquad
\HH^n_R(A_f)\cong\HH^n_\K(A) \cong \K^{m-1}\quad(n>0).\]

\emph{The cohomology $\HH^*_\K(A_f)$.} We have
\begin{align*}
    \Coker \Gamma^0 &= \HH_\K^{0}(A), &   \Coker \Gamma^1 &= \HH_\K^{1}(A), & \Coker \Gamma^n &= 0 \quad (n \geq 2),\\
    \Ker \Gamma^2 & = \langle g^0_m\rangle, & \Ker \Gamma^n &= 0 \quad (n \not =2), &&
\end{align*}
so $\theta=0$, $\overline\Upsilon=0$, $X^1=\Ker\Gamma^2$, $X^2=\HH^0_\K(A)$, $X^3=\HH^1_\K(A)$, $X^j=0$ for $j\geq4$, $\varepsilon^1(g^0_m)=\pm2g^0_m$ and $\varepsilon^2= 0$. By Corollary \ref{c: HH sobre k f circ f},
\[ \HH^n_\K(A_f) \cong
\begin{cases}
    \HH_\K^{0}(A)  \oplus \HH_\K^{0}(A) & \mbox{if $n=0$,}\\
    \HH_\K^{0}(A) \oplus \Coker\varepsilon^{1} & \mbox{if $n>0$ is even,}\\
    \HH_\K^{1}(A)  \oplus \HH_\K^{1}(A) \oplus \Ker \varepsilon^{1} \oplus \K g^0_m & \mbox{if $n$ is odd,}
\end{cases}\]
that is, $\HH^0_\K(A_f) \cong\K^{2m}$ and $\HH^n_\K(A_f)\cong\K^{2m-1}$ for $n>0$ if $\Char\K=0$, and $\HH^n_\K(A_f) \cong \K^{2m}$ for all $n$ if $\Char\K=2$. This agrees with the direct computation, since $A_f\cong\K[x]/(x^{2m})$.
For $m=2$, $A$ is the gentle algebra given by a loop $\alpha$ with $\alpha^2=0$, and $f(\alpha\otimes\alpha)=e_{s(\alpha)}$; since $\Gamma^n\neq0$ for all $n\geq2$, this shows that condition (1) of Theorem \ref{t: gentle anula} cannot be dropped.
\end{example}

\textbf{Acknowledgements.} The authors are grateful to Fiorela Rossi Bertone for many helpful and productive preliminary discussions concerning this article. The authors used the AI assistant Claude (Anthropic) to revise the manuscript and to suggest shorter proofs in Sections 4 and 5; all the results and proofs have been checked by the authors, who take full responsibility for the content of this article.


\begin{thebibliography}{XXXX}
 	
\bibitem[ARS97]{ARS97} M. Auslander, I. Reiten and S.~O. Smal\o, {\it Representation theory of Artin algebras}, 
Cambridge Studies in Advanced Mathematics, 36, Cambridge Univ. Press, Cambridge, 1997.




\bibitem[CSSS]{CSSS}
C. Chaparro, S. Schroll, A. Solotar and M. Suárez-Álvarez, The Hochschild cohomology and the Tamarkin--Tsygan calculus of gentle algebras. arXiv:2311.08003.

\bibitem[CMRS03]{CMRS} C. Cibils, E. Marcos, M.~J. Redondo and A. Solotar, Cohomology of split algebras and of trivial extensions, Glasgow Math. J. {\bf 45} (2003), no.~1, 21--40.

\bibitem[C]{C} M. Crainic, 
On the perturbation lemma, and deformations, arXiv:math/0403266, 2004. 

\bibitem[EM53]{EM53} 	S. Eilenberg and S. Mac Lane, On the groups $H(\Pi,n)$. I, Ann. of Math. (2)  {\bf 58} (1953), 55--106.




 \bibitem[G63]{G63} M. Gerstenhaber, The cohomology structure of an associative ring, Ann. of Math. (2) {\bf 78} (1963), 267--288.
  
 
 \bibitem[G64]{G64} M. Gerstenhaber, On the deformation of rings and algebras, Ann. of Math. (2) {\bf 79} (1964), 59--103.
 

 
 \bibitem[H00]{H00}
 T. Holm, Hochschild cohomology rings of algebras $k[X]/(f)$, Beitr\"age Algebra Geom. {\bf 41} (2000), no.~1, 291--301.


\bibitem [K04]{K04} B. Keller, Hochschild cohomology and derived Picard groups, J. Pure Appl. Algebra {\bf 190} (2004), no.~1--3, 177--196.

\bibitem[LWZ20]{LWZ20} M. Livernet, S. Whitehouse and S. Ziegenhagen, On the spectral sequence associated to a multicomplex, J. Pure Appl. Algebra {\bf 224} (2020), no.~2, 528--535.

\bibitem [L92]{L92}
J.-L. Loday, {\it Cyclic homology}, Grundlehren der mathematischen Wissenschaften, 301, Springer, Berlin, 1992.



 \bibitem[RR18a]{RR18a} M.~J. Redondo and L. Rom\'an, Comparison morphisms between two projective resolutions of monomial algebras, Rev. Un. Mat. Argentina {\bf 59} (2018), no.~1, 1--31.

 
 \bibitem[RR18b]{RR18b} M.~J. Redondo and L. Rom\'an, Gerstenhaber algebra structure on the Hochschild cohomology of quadratic string algebras, Algebr. Represent. Theory {\bf 21} (2018), no.~1, 61--86.
 
 \bibitem[RRRV22]{RRRV22}M.~J. Redondo, L. Román, F. Rossi Bertone and M. Verdecchia, 
Morita invariance for infinitesimal deformations,  Algebr. Represent. Theory {\bf 25} (2022), no.~4, 1037--1059.

\bibitem[RSW04]{RSW04}
V.~Reiner, D.~Stanton and D.~White,
The cyclic sieving phenomenon,
J. Combin. Theory Ser. A {\bf 108} (2004), no.~1, 17--50.
 
\bibitem[W94]{W94} C.~A. Weibel, {\it An introduction to homological algebra}, Cambridge Studies in Advanced Mathematics, 38, Cambridge Univ. Press, Cambridge, 1994.

\bibitem[W19]{W19} S.~J. Witherspoon, {\it Hochschild cohomology for algebras}, Graduate Studies in Mathematics, 204, Amer. Math. Soc., Providence, RI, 2019.
	
\end{thebibliography}
\end{document}